\documentclass[a4paper,12pt]{amsart}
\input{macros}
\usepackage[margin=.99in]{geometry}
\setlist{ 
	listparindent=\parindent,
	parsep=0pt,
}
\setlist[itemize]{topsep=3pt, itemsep=2pt}

\numberwithin{equation}{section}

    \author[Jefferson Baudin]{Jefferson Baudin}
  \address{Department of Mathematics, Stockholm University \newline
  \indent Albano Hus 1, Stockholm, Sweden}
  \email{jefferson.baudin@outlook.com}

  \author[Zsolt Patakfalvi]{Zsolt Patakfalvi}
  \address{\'Ecole Polytechnique F\'ed\'erale de Lausanne, Chair of Algebraic Geometry \newline 
    \indent MA C3 625 (Bâtiment MA), Station 8, CH-1015 Lausanne}
  \email{zsolt.patakfalvi@epfl.ch}

  \author[Yang Zhang]{Yang Zhang}
  \address{\'Ecole Polytechnique F\'ed\'erale de Lausanne, Chair of Algebraic Geometry \newline 
    \indent MA C3 595 (Bâtiment MA), Station 8, CH-1015 Lausanne}
  \email{yang.zhang@epfl.ch}

  \subjclass[2020]{14J10, 14J32, 14F30, 14G17} 
  \keywords{Hyperbolicity, trivial canonical bundle, $F$-isocrystals}

\title[Hyperbolicity of moduli spaces of $K$-trivial varieties]{Hyperbolicity of moduli spaces of $K$-trivial varieties in positive characteristic}
\begin{document}
	
\begin{abstract}
    We show that any smooth projective family $f \colon X \to Y$ of varieties with trivial canonical bundle over a smooth projective base $Y$ over an algebraically closed field of positive characteristic is isotrivial, provided that there exists a fiber  $X_y$ satisfying $H^{\dim(X_y)}(X_y, W\cO_{X_y, \bQ}) \neq 0$, and either $Y$ has virtually solvable fundamental group, or satisfies $\mu_{\max}(\Omega^1_Y) \leq 0$. This result is sharp in the sense that, for example, the excluded loci in the moduli spaces of principally polarized abelian varieties are covered by $\bP^1$'s, which give non-isotrivial families even after forgetting the polarization (and there is a similar result for K3 surfaces too). Also, the assumptions on the base are close to some of the best known results in characteristic zero, and hence believed to be close to optimal.  

    During the proof, we also show that any $F$-isocrystal over a smooth projective variety $Y$ with $\mu_{\max}(\Omega^1_Y) \leq 0$ has constant slopes, generalizing results of Tsuzuki and d'Addezio on abelian varieties.
\end{abstract}	

    \maketitle
	\tableofcontents
\section{Introduction}

\subsection{Historical motivation}
Hyperbolicity has been a central notion in most geometry theories including differential, complex, algebraic and arithmetic geometry (for some surveys see \cite{Izzet_The_artihmetic_and_the_geometry_of_Kobayashi_hyperbolicity,Javanpeykar_The_Lang_Vojta_conjectures_on_projective_pseudo_hyperbolic_varieties}). Already, being of general type is a hyperbolicity notion. However,  there are many more non-equivalent hyperbolicity notions of many different flavors from the above fields. In the present article we call $Z$ hyperbolic, if it does not admit morphisms $Y \to Z$ with positive dimensional image from a non-hyperbolic projective variety $Y$. To use this definition, we will have to specify what non-hyperbolic means. We use two separate notions for this (see \autoref{main_thm}), where we expect some relationship between them. These kinds of hyperbolicity notions are interesting only for spaces with plenty of compact subspaces. In particular, it is really interesting only for non quasi-affine spaces. We refer the reader to \autoref{rem:real_hyperbolic} for an explanation of why the moduli spaces we consider are not quasi-affine.

\begin{remark}[\emph{History: $\fM_g$ in characteristic $0$ and over rings of integers of number fields}]
One famous hyperbolic space is the stack $\mathfrak{M}_g$ of smooth curves of genus $g$. See \cite{Shafarevich_Algebraic_number_fields,Parshin_Algebraic_curves_over_function,Arakelov_Families_of_algebraic_curves_with_fixed_degeneracies} for the original question and proofs that there are no non-general type curves mapping finitely to $\mathfrak{M}_g$. This is one of Shafarevich's famous conjectures. The number field version of the statement was shown by Abrashkin and Fontaine \cite{Fontaine_Schemas_propres_et_lisses_sur_Z,Abrashkin_Modular_representations_of_the_Galois_group_of_a_local_field_and_a_generalization_of_the_Shafarevich_conjecture} and it states that $\mathfrak{M}_g$ does not have a $\bZ$-point. Both the geometric and the number field versions are coming with the statement that from general curves or rings of integers of number fields there are finitely many (finite) maps to $\fM_g$. This was one of the results why Faltings was awarded the Fields medal \cite{Faltings_Endlichkeitssaetze_fuer_abelsche_Varietaeten_ueber_Zahlkoerpern}.
\end{remark}

\begin{remark}[\emph{History: $\fM^{\K-triv/\can}_{d,h}$ in characteristic $0$}]
\label{rem:char_0_higher_dim}
Generalizing the above conjecture of Shafarevich to higher dimensions, Viehweg and Zuo showed that over $\bC$ given a generically finite morphism $T \to \mathfrak{M}^{\K-triv/\can}_{d,h}$ from a smooth irreducible projective variety to the moduli stack of either polarized $K$-trivial manifolds or of canonically polarized manifolds, we have $\mu_{\max}(\Omega^1_T) >0$ \cite{Viehweg_Zuo_Base_spaces_of_non_isotrivial_families_of_smooth_minimal_models}. Viehweg also conjectured that $T$ as above is of general type, which then was also shown in \cite{Patakfalvi_Viehweg_s_hyperbolicity_conjecture_is_true_over_compact_bases,Campana_Peternell_Geometric_stability_of_the_cotangent_bundle_and_the_universal_cover_of_a_projective_manifold,Campana_Paun_Orbifold_generic_semi_positivity_an_application_to_families_of_canonically_polarized_manifolds}. See also \cite{Taji_Hyperbolicity_for_Campana_special_varieties} for hyperbolicity results with the weaker notion of special varieties in the sense of Campana.
\end{remark}

\begin{remark}[\emph{History: positive characteristic}]
\label{rem:pos_char}
The positive characteristic story  is far less developed. To the best of the authors' knowledge, the only non-quasi-affine moduli space for which it is known that there are no finite morphisms into it from (geometrically) rational or elliptic curves is  $\mathfrak{M}_{g}$, by the result of Szpiro \cite[Theorem 3.3.a]{Szpiro_Sur_le_theoreme_de_rigidite} (see also \cite{Tsuzuki_Constancy_of_Newton_polyong_of_F_isocrystals_on_AVs_and_isotriviality_of_families_of_curves} for more general bases). On the other hand, Moret-Bailly \cite{Moret_Bailly_Familles_de_courbes_et_de_varietes_abeliennes_sur_P1_II} constructed a non-isotrivial family of principally polarized abelian surfaces over $\bP^1$, so $\cA_2$ is not hyperbolic in positive characteristic (see also \cite{Rossler_Schroer_Moret_Bailly_families_and_non_liftable_schemes}, or \autoref{Witt_ss_locus_covered_by_P1_AV} for more such families). Taking relative Kummer varieties also leads to non-isotrivial families of K3 surfaces over $\bP^1$ in odd characteristic (see also \cite{Bragg_Lieblich_Twistor_spaces_for_supersingular_K3_surfaces} and \autoref{families:of_K3s} for more such families). In order to obtain positive hyperbolicity results for these moduli, we therefore need to ask for additional hypotheses.
\end{remark}

\subsection{Results}
\label{sec:results}
\emph{We work over an algebraically closed field $k$ of characteristic $p>0$.} 

\begin{definition}
Let $X$ be a smooth projective variety of dimension $d$ over $k$. We say that $X$ is $K$-trivial  if $\omega_X \cong \cO_X$, where $\omega_X \coloneqq \Omega^d_X$. When $X$ is $K$-trivial, we say that $X$ is \emph{Witt-supersingular}, if $H^d(X, W\cO_{X,\bQ})=0$.
\end{definition}



Intuitively, our main theorem states that the moduli space of $K$-trivial varieties is hyperbolic, except if we test it with maps from non-hyperbolic variety $Y$ with image in the Witt-supersingular locus. See \autoref{rem:real_hyperbolic} and \autoref{rem:supersingular_P_1_covered} for a discussion about Witt-supersingularity, and why the non Witt-supersingular locus contains many compact subspaces in several cases.

We are left to explain the non-hyperbolicity notions we are using for $Y$. One of these conditions is that $\mu_{\max}(\Omega^1_Y)\leq 0$, which is the opposite of the  condition that Viehweg-Zuo proved (see \autoref{rem:char_0_higher_dim}), and in characteristic zero implies specialness in the sense of Campana. This assumption also appeared in
\cite{Esnault_Shiho_Convergent_isocrystals_on_simply_connected_varieties}, from which \autoref{main_thm_isocrystals} draws its origin. We expect this condition to imply that the fundamental group is virtually abelian in any characteristic. Nevertheless, our other possible condition on $Y$ is along this line, just more general: $\pi_1^{\et}(Y)$ is virtually solvable.

We phrase our precise result in terms of families:

\begin{thmletter}[{\autoref{thm_isotriviality} and \autoref{sec:supersingular}}]\label{main_thm}
    If $f \colon X \to Y$ is a smooth projective family of $K$-trivial varieties between smooth projective varieties, such that $f$ has at least one non Witt-supersingular fiber,   
    and that either
    \begin{enumerate}
        \item $\pi_1^{\et}(Y)$ is virtually solvable, or
        \item $Y$ is birational to a smooth projective variety $Y'$ with $\mu_{\max}(\Omega^1_{Y'}) \leq 0$.
    \end{enumerate}
    Then $f$ is isotrivial.

    {\scshape Addendum 1:} There exists a finite morphism $T \to Y$ and an isomorphism $X \times_Y T \cong X_y \times T$ over $T$ for any $y \in Y(k)$. Furthermore, we may choose $T \to Y$ as the composition of an étale morphism and a power of the Frobenius.

    {\scshape Addendum 2:} The above statement is sharp in the sense that every Witt-supersingular K3 surface (if $p \neq 2$) or principally polarized abelian variety appears as a fiber of a non-isotrivial smooth projective family of $K$-trivial varieties over $\bP^1$.
\end{thmletter}

\begin{remark}[{\emph{Our hypotheses give non quasi-affine subspaces of moduli}}]
\label{rem:real_hyperbolic}
To the best of our knowledge, this is the first hyperbolicity result in positive characteristic for moduli spaces of higher dimensional varieties, pertaining to loci that contain compact subspaces (for example as opposed to the ordinary locus in $\cA_g$, which is quasi-affine \cite{Moret_Bailly_Pinceaux_de_varietes_abeliennes, Oort_A_stratification_of_a_moduli_space_of_AVs}).

Indeed, in the non-Witt-supersingular locus of the moduli space $\mathcal{A}_g$  of principally polarized abelian varieties of dimension $g \geq 2$ there are compact subspaces, because the Witt-supersingular locus has codimension $2$ and there exists a compactification with boundary of codimension at least $2$  \cite[Chapter~V, Theorem~2.5]{Faltings_Chai_Degeneration_of_Abelian_Varieties}. Hence, one can simply take general complete intersection curves in the coarse moduli space of the above locus, and take a finite cover of their preimage in the stack. 

For the moduli of quasi-polarized K3 surfaces $\mathcal{F}_{2d}$, examples of compact subspaces can be obtained for $p \neq 2$, by applying the relative Kummer construction to the above obtained non-isotrivial families $f\colon X \to Y$ of abelian surfaces over compact curves (this indeed produces non-isotrivial families, by combining \cite[Theorem 1.2.(iii)]{Li_Zou_A_note_on_Fourier_Mukai_partners_of_abelian_varieties_over_positive_characteristic_fields} and \cite[Corollary 9.42]{Huybrechts_Fourier_Mukai_transforms}). Similarly to the case of abelian varieties, one should get many more compact subspaces of $\cF_{2d}$ from moduli-theoretic/period domain arguments that what we just produced. However, since this will leave the realm of polarized families, it would make more sense to obtain isotriviality statements for more general proper morphisms in this case, as opposed to projective, and we should also include algebraic spaces (which appear as simultaneous resolutions of canonical models of K3 surfaces with respect to the quasi-polarization). We generalized our result in the proper case in this situation in \autoref{proper_version}, but we did not cover the case of algebraic spaces. Most likely, this further generalization would be formal from our methods, and we leave it to the interested reader.


It seems that in the moduli of strict Calabi--Yau varieties, the picture is at least partially similar to that of $\mathcal{A}_g$ or $\cF_{2d}$. That is, based on \cite[Section 6]{Kawakami_Takamatsu_Yoshikawa_Fedder_type_criteria_for_quasi_F_splittings_I}, we expect that the Witt-supersingular locus has  high codimension. We do not have a clear expectation on the other hand  about the existence of a compactification with small boundary. In the hyperkähler setting however, \cite{Zou_Quasi_F_split_primitive_symplectic_varieties_in_positive_characteristic} shows that the Witt-supersingular is either divisorial or everything. 
\end{remark}

\begin{remark}[{\emph{Hypothesis on the fibers}}]
\label{rem:supersingular_P_1_covered}
The sharpness part of \autoref{main_thm} is presented in \autoref{sec:supersingular}. The main ingredients are works of Oort \cite{Oort_Subvarieties_of_moduli_spaces,Oort_Which_abelian_surfaces_are_products_of_elliptic_curves} and Moret-Bailly \cite{Moret_Bailly_Familles_de_courbes_et_de_varietes_abeliennes_sur_P1_II} (see also \cite{Rossler_Schroer_Moret_Bailly_families_and_non_liftable_schemes}) on abelian varieties, and Ogus' Torelli theorem for supersingular K3 surfaces \cite{Ogus_A_crystalline_Torelli_theorem_for_supersingular_K3_surfaces}, as well as the positive characteristic twistor spaces constructions of \cite{Bragg_Lieblich_Twistor_spaces_for_supersingular_K3_surfaces}. 

The Witt-supersingular condition is equivalent to supersingularity for K3 surfaces, and to having $p$-rank at most $\dim(A) -2 $ for abelian varieties. In particular, for abelian varieties it is a weaker condition than being supersingular. For references see the paragraph below. As an explicit example, abelian 3-folds have 5 Newton strata, with the slopes on $H^1(A, W \cO_{A,\bQ})$ being:
\begin{enumerate}
    \item $(0,0,0)$,
    \item $(0,0, 1/2, 1/2)$,
    \item $(0,1/2,1/2, 1/2, 1/2)$,
    \item $(1/3,1/3,1/3, 2/3, 2/3, 2/3)$, and 
    \item $(1/2,1/2,1/2, 1/2, 1/2, 1/2)$.
\end{enumerate}
The Witt-supersingular locus is the union of the last three loci, while only the last one is supersingular.

A $K$-trivial variety $Z$ is non Witt-supersingular as long as it is quasi-$F$-split (\cite{Yobuko_Quasi_F_splitting_and_lifting_of_CY_varieties}), and that either $H^{d - 1}(Z, \cO_{Z}) = 0$, or both crystalline cohomology groups $H^d_{\crys}(Z/W)$ and $H^{d + 1}_{\crys}(Z/W)$ are $p$-torsion free, see \cite[Lemma 4.3]{Baudin_On_the_global_and_local_geometry_of_K_trivial_qFsplit_varieties} and \cite[Theorem 7.1]{Quasi_F^e_splittings_and_quasi-F_regularity}. These show the above stated characterization of Witt-supersingularity in the K3 and abelian case (\cite{Yobuko_Quasi_F_split_and_Hodge_Witt}). On the other hand, a singular (equiv. globally $F$-split) Enriques surface $S$ in characteristic $2$ satisfies $H^2(X, W\cO_{S, \bQ}) = 0$, while $\omega_S \cong \cO_S$. It would be interesting to disprove the existence (or find an example) of a smooth family of Enriques surfaces over $\bP^1_{\bF_2}$, where the general fiber is globally $F$-split and the special fiber is supersingular.

\end{remark}

\begin{remark}[{\emph{On the $\mu_{\max}(\Omega^1_Y) \leq 0$ hypothesis on the base}}] 
    If $Y$ is a smooth projective variety satisfying one of the following conditions, then it satisfies $\mu_{\max}(\Omega^1_Y) \leq 0$:
    \begin{enumerate}
        \item $Y$ is globally $F$-split, by \cite[Theorem 1.8]{Jovinelly_Lehmann_Riedl_Globally_F_regular_varieties_are_rationally_chain_connected};
        \item $Y$ is quasi-$F$-split with $K_Y \equiv 0$, by \cite[Theorem D]{Baudin_On_the_global_and_local_geometry_of_K_trivial_qFsplit_varieties};
        \item $Y$ is not uniruled, $K_Y \equiv 0$ and $p \geq (\dim(Y) - 1)(\dim(Y) - 2)$ by \cite[Corollary 3.3]{Langer_Generic_positivity_and_foliations_in_positive_characteristic}. One can in fact remove this lower bound on $p$ assuming resolution of singularities. Indeed, combining existence of resolutions and \cite[Theorem 1.1]{Patakfalvi_Pseudo_effectivity_of_the_relative_canonical_divisor_and_uniruledness_in_positive_characteristic} shows that given any finite purely inseparable morphism $T \to Y$ with $T$ normal, we have that $K_{T/Y} \equiv K_T$ is pseudo-effective. We can then apply the same proof as that of \cite[Theorem 3.6]{Jovinelly_Lehmann_Riedl_Globally_F_regular_varieties_are_rationally_chain_connected}.
    \end{enumerate}
\end{remark}

\begin{remark}[{\emph{On the étale fundamental group hypothesis on the base}}]
    The following smooth projective varieties are known to have virtually abelian fundamental group (recall that the étale fundamental group is a birational invariant of smooth projective varieties \cite[Corollaire X.3.4]{SGA1}):
    \begin{itemize}
        \item a rationally chain connected variety (\cite[Proposition 8.5]{Chambert_Loir_Points_rationnels_et_groupes_fondamentaux});
        \item a surface $S$ of Kodaira dimension zero, or which admits a genus zero fibration to an elliptic curve;
        \item a smooth projective globally $F$-split variety $Y$ with $-K_Y$ semiample, whose augmented irregularity $\bighat{q}(Y)$ is at least $\dim(Y) - 2$ (\cite[Corollary 1.13]{Ejiri_Splitting_of_algebraic_fiber_spaces_with_nef_relative_anti_canonical}).
    \end{itemize}
\end{remark}

As an immediate corollary of our methods and of \cite[Theorem 1.5]{Tsuzuki_Constancy_of_Newton_polyong_of_F_isocrystals_on_AVs_and_isotriviality_of_families_of_curves} (see also the earlier works \cite{Szpiro_Sur_le_theoreme_de_rigidite, Tamagawa_Finiteness_of_isomorphism_classes_of_curves_in_pos_char_with_prescribed_fund_groups, Saidi_On_complete_families_of_curves_with_a_given_fund_group_in_pos_char}), we deduce the following result for curve families:

\begin{thmletter}\label{main_theorem_curves}
    Let $f \colon X \to Y$ be a smooth projective family of curves, with $X$ and $Y$ smooth projective. Assume that one of the following conditions is satisfied:
    \begin{enumerate}
        \item $\pi_1^{\et}(Y)$ is virtually solvable; 
        \item $Y$ is birational to a smooth projective variety $Y'$ satisfying $\mu_{\max}(\Omega^1_{Y'}) \leq 0$.
    \end{enumerate}
    Then for any $y, y' \in Y(k)$, we have that $X_y \cong X_{y'}$.
\end{thmletter}

Let us now explain our methods, drawing inspiration from \cite{Tsuzuki_Constancy_of_Newton_polyong_of_F_isocrystals_on_AVs_and_isotriviality_of_families_of_curves, Achinger_Zdanowicz_Serre_Tate_theory_for_CY_varieties}. Fix $f \colon X \to Y$ as in \autoref{main_thm}, and let us assume that $f_*\cO_X = \cO_Y$ for simplicity. By deep semipositivity results now established in positive characteristic too \cite{Patakfalvi_Zdanowicz_Beauville_Bogomolov_in_pos_char, Ejiri_Splitting_of_algebraic_fiber_spaces_with_nef_relative_anti_canonical, Zhang_A_Criterion_for_associated_bundles_and_the_weak_Beauville_Bogomolov_decomposition}, it is enough to show that $\omega_{X/Y}$ is numerically trivial. In fact, we show that $\omega_{X/Y}$ is trivialized by a finite étale cover. Given that $f$ is fibered in $K$-trivial varieties, it is enough to show that, possibly after a finite étale base change over the base, we have $f_*\omega_{X/Y} \cong \cO_Y$. 

Over the complex numbers, the key to prove such results is to understand the polarized variation of Hodge structures underlying $R^df_*\bC_X$. Thanks to hyperbolicity of the period domain, it is enough to show that the local system $R^df_*\bC_X$ is trivialized by a finite étale cover, or equivalently that it has finite monodromy. Since it is known that its monodromy group is semisimple, the assertion follows immediately when $\pi_1(Y)$ is virtually solvable, and follows from \cite[Theorem 7.8]{Campana_Orbifolds_special_varieties_and_classification_theory} when $\mu_{\max}(\Omega^1_Y) \leq 0$. \\

It seems to us that the correct analogues of variation of Hodge structures in positive characteristic are \emph{$F$-isocrystals}, at least in this context. Briefly, a crystal on a smooth variety $X$ admitting a $p$-adic lift $\cX$ is a vector bundle with a connection on $\cX$, together with some $p$-adic convergence hypothesis. It turns out that the underlying category does not depend on the lift $\cX$, so we can glue them to obtain a category of crystals over any smooth variety $X$ (e.g. via the crystalline site). The category of isocrystals is that of crystals after inverting $p$, and an $F$-isocrystal $\cM$ is an isocrystal together with an isomorphism $F^*\cM \to \cM$. Isocrystals are therefore the analogues of vector bundles with connections, and it turns out that the Frobenius action allows one to recover the (rational) Hodge filtration \cite[Corollaire II.3.5]{Illusie_Complexe_de_de_Rham_Witt_et_cohomologie_cristalline}. The way this works is to look at \emph{slopes} of the Frobenius action, which are essentially its eigenvalues. With this in mind, the analogue of \vspace{.3em}

\begin{center}
    ``the Hodge filtration on $R^df_*\bC_X$ is constant''
\end{center} becomes
\begin{center}
    ``the slopes of the Frobenius action on the isocrystal  \\
    $R^df_*\cO_{X/K}$ are constant. \vspace{.1em}''
\end{center}
Once we have this result at hand, we immediately deduce that all (closed) fibers $X_{y'}$ satisfy $H^d(X_{y'}, W\cO_{X_{y'}, \bQ}) \neq 0$. We then use this uniform non-vanishing and a careful analysis of the Frobenius action on the Witt cohomology of such varieties to obtain an isomorphism $F^{h, *}R^df_*\cO_X \to R^df_*\cO_X$ for some $h > 0$. This immediately shows that $R^df_*\cO_X$ is a torsion line bundle, so this is also the case of its dual $f_*\omega_{X/Y}$. \\

In the case of virtually solvable fundamental group, showing that $R^df_*\cO_{X/K}$ has constant slopes follows from similar arguments as in the complex case, which we described previously. Our approach is to use the $\ell$-adic theory developed to argue that the local system $R^df_*\overline{\bQ}_{\ell}$ is trivialized by a finite étale cover (thanks to the theory developed in \cite{Deligne_Weil_II}), and then deduce that the same result holds on the isocrystal level thanks to $\ell$-independence type results \cite{Kedlaya_Fourier_transforms_and_p_adic_Weil_II, Abe_Langlands_correspondence_for_isocrystals, daddezio_The_monodromy_groups_of_lisse_sheaves_and_overconvergent_F_isocrystals}, at least when the family is defined over $\overline{\bF}_p$. For general base field, we use a standard spreading out argument to deduce constancy of the slopes. \\

To prove our isotriviality theorem when $\mu_{\max}(\Omega^1_Y) \leq 0$, we prove the following result, inspired by the work of \cite{Esnault_Shiho_Convergent_isocrystals_on_simply_connected_varieties} and generalizing results of \cite{Tsuzuki_Constancy_of_Newton_polyong_of_F_isocrystals_on_AVs_and_isotriviality_of_families_of_curves, daddezio_Slopes_of_F_isocrystals_over_abelianvarieties}:

\begin{thmletter}\label{main_thm_isocrystals}
    Let $Y$ be a smooth projective variety such that $\mu_{\max}(\Omega^1_Y) \leq 0$, and let $\cM$ be an $F$-isocrystal on $Y$. Then $\cM$ has constant slopes.
\end{thmletter}

Let us comment on a potential generalization of this last theorem. A result of d'Addezio (\cite[Proposition 3.2]{daddezio_Slopes_of_F_isocrystals_over_abelianvarieties}) shows that if $\cM$ is an $F$-isocrystal with abelian monodromy, then $\cM$ automatically has constant slopes. It is not hard to generalize his result to $F$-isocrystals with virtually abelian monodromy. One could therefore ask for the converse: is it true that any (convergent) isocrystal on a smooth projective variety $Y$ with $\mu_{\max}(\Omega^1_Y) \leq 0$ has virtually abelian monodromy? Over the complex numbers, the analogue of this question has a positive answer by \cite[Theorem 7.8]{Campana_Orbifolds_special_varieties_and_classification_theory}, since a variety satisfying $\mu_{\max}(\Omega^1_Y) \leq 0$ is special in the sense of Campana. \\

\noindent\textbf{Acknowledgements.} The idea of this project first arose from discussions between the first author, Marta Benozzo and Iacopo Brivio three years ago, during a visit at Imperial College London. He wishes to express them his gratitude, and for the hospitality. We would also like to thank Fabio Bernasconi, Léo Navarro Chafloque,  Marco d'Addezio, Hélène Esnault, Stefano Filipazzi, Lucas Gerth, Archi Kaushik, Gebhard Martin, Niklas Müller and Quentin Posva for interesting discussions related to the content of this article. 

JB, ZsP and YZ were funded by grant \#20021/231484 from the
Swiss National Science Foundation. Additionally, JB was also funded by the Postdoc.Mobility fellowship from the Swiss National Science Foundation. \\

\noindent\textbf{AI disclosure.} ChatGPT 6 Astra was used to search for references, and to obtain the results of \autoref{sec:supersingular} (namely the second addendum of \autoref{main_thm}), which are reworked versions of  the initial ChatGPT suggestions. All the other arguments in the paper are solely due to the authors.

After our first draft was finished, we also used it to proofread our paper, and to look for typos. \\

\noindent\textbf{Notations.} Throughout, we fix an algebraically closed field $k$ of characteristic $p > 0$. A variety denotes an integral, separated scheme of finite type over $k$. Given a smooth projective variety $X$ together with an ample line bundle $H$ and a torsion-free coherent sheaf $\cM$, we set $\mu_{\max, H}(\cM) \in \bQ$ to be the maximum of the quantities $(\det(\cF)\cdot H^{n-1})/\rank(\cF)$, for $\cF \inc \cM$ a non-zero (torsion-free) coherent subsheaf. We will loosely say that $\mu_{\max}(\Omega^1_X) \leq 0$ if there exists an ample line bundle $H$ on $X$ such that $\mu_{\max, H}(\Omega^1_X) \leq 0$.

Given a ring $R$ in positive characteristic, we denote by $W_nR$ its $n$'th truncated Witt vectors, together with its usual Frobenius and Verschiebung operations (see e.g. \cite{Quasi_F_splittings_I}). Given an $\bF_p$-scheme $X$, we denote by $W_n\cO_X$ the sheaf of abelian groups on $X$ whose value at some open $U \inc X$ is $W_n(\cO_X(U))$. We also set $W\cO_X \coloneqq \lim W_n\cO_X$, and $K \coloneqq \Frac(W(k))$. 

Given an additive category $\cA$, its $\bQ$-linearization $\cA_{\bQ}$ denotes the additive category whose objects are the same as $\cA$, but whose $\Hom$-groups are tensored by $\bQ$ (in particular, multiplication by any integer $n > 0$ becomes invertible in this $\bQ$-linearized category, so $n$-torsion objects become zero). The image of an object $M \in \cA$ to $\cA_{\bQ}$ is denoted $M_{\bQ}$.

\section{Slopes of $F$-isocrystals on certain special varieties}

The objective of this section is to prove \autoref{main_thm_isocrystals}. We first set up the notations and terminology that we will use.

\begin{notation}[Crystalline site, $F$-isocrystals, slopes]\label{notation_crystals}
    We will mostly follow the standard references \cite{Berthelot_Cohomologie_cristalline_des_schemas_de_caracteristique_p, Berthelot_Ogus_Notes_on_crystalline_cohomology}. Given a $k$-scheme $X$ (not necessarily of finite type), we let $(X/W_n)_{\crys}$ denote the crystalline site of $X$ over $W_n(k)$, where we endow $(W_n(k), (p))$ the structure of a PD-ring via the usual rule $\gamma_n(p) = p^n/n!$ (see e.g. \stacksproj{07GK} for the definition of divided powers). Explicitly, this site consists of PD-thickenings $(U \inj T, \delta)$: here, $U \inc X$ is a Zariski open, $T$ is a $W_n(k)$-scheme, and the ideal $\ker(\cO_T \to \cO_U)$ is endowed with a PD-structure $\delta$ compatible with that on $W_n(k)$. We also set $(X/W)_{\crys} \coloneqq \bigcup_{n \geq 1} (X/W_n)_{\crys}$. Throughout, let $S = W_n$ or $W$. The sheaf of rings in $(X/S)_{\crys}$ sending a PD-thickening $(U \inj T, \delta)$ to $\Gamma(T, \cO_T)$ is denoted $\cO_{X/S}$. The abelian category of $\cO_{X/S}$-modules is denoted by $\Mod(\cO_{X/S})$.
    
    Let $\cM$ be a sheaf of $\cO_{X/S}$-modules, and let $(U \inj T, \delta) \in (X/S)_{\crys}$. We then have a natural restriction $\cM_T$ as an $\cO_T$-module on $T$. We say that $\cM$ is a locally quasi-coherent (resp. locally finitely generated, locally free of finite rank) $\cO_{X/S}$-module if $\cM_T$ is a quasi-coherent (resp. locally finitely presented, locally free of finite rank) $\cO_T$-module for all $(U \inj T, \delta) \in (X/S)_{\crys}$. Given a morphism $f \colon (U \inj T, \delta) \to (U' \inj T', \delta')$ in $(X/S)_{\crys}$, we obtain a natural morphism $f_T^*\cM_{T'} \to \cM_T$, where $f_T \colon T \to T'$ is the underlying map of schemes. We say that $\cM$ is a \emph{crystal} if all the maps above are isomorphisms. The full subcategory of $\Mod(\cO_{X/S})$ consisting of locally quasi-coherent and finitely generated crystals is denoted $\Crys(X/S)$. 
    
    An object $\cE \in \Mod(\cO_{X/W})_{\bQ}$ is an \emph{isocrystal} if it can be written as $\cE = E_{\bQ}$, for $E \in \Crys(X/W)$. An \emph{$F$-isocrystal} is a pair $(\cE, \phi)$, where $\cE$ is an isocrystal and $\phi \colon F^*\cE \to \cE$ is an isomorphism. In order to agree with usual notations, we will denote the image of $\cO_{X/W}$ in $\Mod(\cO_{X/W})_{\bQ}$ by $\cO_{X/K}$, which is then an $F$-isocrystal.
    
    We say that a crystal $E \in \Crys(X/W)$ is a \emph{lattice} of an isocrystal $\cE$ if $E$ is $p$-torsion free (i.e. $(\cdot p) \colon E \to E$ is injective) and $E_{\bQ} \cong \cE$.

    If $X$ is smooth, we say that an isocrystal $\cE$ is \emph{convergent} if for all $e > 0$, there exists an isocrystal $\cE^{(e)}$ such that $F^{e, *}\cE^{(e)} \cong \cE$ (this is not the original definition, but it is nevertheless equivalent, see \cite[Remark 2.4]{Esnault_Shiho_Convergent_isocrystals_on_simply_connected_varieties}, \cite[Corollary 4.10]{Ogus_F_isocrystals_and_de_Rham_cohomology_II}).
    
    Let us finish with the theory of slopes. It follows from the definitions that the category of isocrystals on $\Spec k$ is simply isomorphic to that of finite dimensional $K$-vector space, so an $F$-isocrystal on $\Spec k$ is a pair $(V, \phi)$ consisting of a finite dimensional $K$-vector space $V$ and an isomorphism $\phi \colon F^*V \to V$. For example, given $\lambda \coloneq r/s \in \bQ$ with $r, s$ coprime integers with $s > 0$, define an $F$-isocrystal $V_{\lambda}$ with free basis $v_1, \dots, v_s$ and Frobenius action as follows $v_1 \mapsto v_2 \mapsto \dots \mapsto v_s \mapsto p^rv_1$. Since $k$ is algebraically closed, the Dieudonné-Manin classification asserts that any $F$-isocrystal $V$ can be uniquely written as $V \cong \bigoplus_{\lambda \in \bQ} V_{\lambda}^{\oplus n_{\lambda}}$ with integers $n_{\lambda} \geq 0$. The numbers $\lambda \in \bQ$ for which $n_{\lambda} \neq 0$ are called the \emph{slopes} of $V$, and $n_{\lambda}$ denotes their multiplicity. 
    
    Now, let $\cE$ be an $F$-isocrystal on a $k$-scheme $X$. We say that $\cE$ has \emph{constant slopes} or \emph{constant Newton polygon} if the slopes (counted with multiplicity) of the $F$-isocrystals $i_x^*\cE$ do not depend on the choice of geometric point $i_x \colon x \to X$ (we see $i_x^*\cE$ is seen as an $F$-isocrystal on $\Spec(k(x))$).
\end{notation} 

Several times throughout the paper, we will use the following result:

\begin{thm}\label{Berthelot_conjecture}
    Let $f \colon X \to Y$ be a smooth proper morphism between smooth varieties, and fix $i \geq 0$. Then the $\cO_{Y/K}$-module $R^if_*\cO_{X/K}$ is an $F$-isocrystal (in fact, it extends to an overconvergent $F$-isocrystal). In addition, the following base change properties hold:

    \begin{enumerate}
        \item for any morphism $g \colon T \to Y$ between smooth varieties, if we consider the Cartesian diagram 
        \[ \begin{tikzcd}
            S \arrow[r, "g'"] \arrow[d, "f'"] & X \arrow[d, "f"] \\
            T \arrow[r, "g"]                  & Y,               
        \end{tikzcd} \] then we have natural isomorphisms of $F$-isocrystals \[   g^*R^if_*\cO_{X/K} \cong R^if'_*\cO_{S/K}; \]
        \item for any geometric point $y \to Y$, the fiber of $R^if_*\cO_{X/K}$ at $y$ agrees with the crystalline cohomology group $H^i_{\crys}(X_y/K(y))$, where we set $K(y) \coloneqq \Frac(W(k(y)))$.
    \end{enumerate}
\end{thm}
\begin{proof}
    The statement that $R^if_*\cO_{X/K}$ is an $F$-isocrystal is in \cite[Section 3]{Ogus_F_isocrystals_and_de_Rham_cohomology_II} (see also \cite[Propositions A.1 and A.7]{Morrow_A_variational_Tate_conjecture_in_crystalline_cohomology}). The fact that $R^if_*\cO_{X/K}$ extends as an overconvergent $F$-isocrystal is proven in full generality in \cite{Ertl_Vezzani_Berthelot_conjecture_via_homotopy_theory}. The base change properties follow from \cite[Proposition A.7]{Morrow_A_variational_Tate_conjecture_in_crystalline_cohomology}.
\end{proof}

Before moving on to showing constancy of Newton polygons under our hypotheses, let us deduce \autoref{main_theorem_curves} from it:

\begin{proof}[Proof of \autoref{main_theorem_curves} assuming \autoref{constant_slopes_when_virtually_abelian_etale_fundamental_group} and \autoref{thm:isocrystals_on_non_positive_have_constant_slopes}]
    Let $X \xrightarrow{g} Z \xrightarrow{h} Y$ denote the Stein factorization of $f$. Note that $h$ is étale and $g$ is smooth, since $f$ is smooth. Combining \cite[Theorem 1.5 and Proposition 2.7.(1)]{Tsuzuki_Constancy_of_Newton_polyong_of_F_isocrystals_on_AVs_and_isotriviality_of_families_of_curves}, it is enough to show that if $Y$ satisfies the hypotheses of \autoref{main_thm_isocrystals}, then for any smooth proper family $\psi \colon T \to Z$ and any $i \geq 0$, the $F$-isocrystal $R^i\psi_*\cO_{T/K}$ has constant slopes. Since $h_*R^i\psi_*\cO_{T/K} = R^i(h \circ \psi)_*\cO_{T/K}$, it is enough to show the same result on $Y$ by (the proof of) \cite[Proposition 2.8.(2)]{Tsuzuki_Constancy_of_Newton_polyong_of_F_isocrystals_on_AVs_and_isotriviality_of_families_of_curves}. If $\pi_1^{\et}(Y)$ is virtually solvable, this follows from \autoref{constant_slopes_when_virtually_abelian_etale_fundamental_group}. If $Y$ is birational to a smooth projective variety $Y'$ with $\mu_{\max}(\Omega^1_{Y'}) \leq 0$, then this follows from \autoref{thm:isocrystals_on_non_positive_have_constant_slopes} and \cite[Proposition 2.8.(1)]{Tsuzuki_Constancy_of_Newton_polyong_of_F_isocrystals_on_AVs_and_isotriviality_of_families_of_curves}.
\end{proof}

\subsection{Gauss-Manin isocrystals on varieties with virtually solvable étale fundamental group}

Our proof of the constancy of slopes theorem below was influenced by those of \cite[Theorem 4.3]{daddezio_Slopes_of_F_isocrystals_over_abelianvarieties} and \cite[Theorem 1.3]{Esnault_Shiho_Chern_classes_of_crystals}.

\begin{thm}\label{constant_slopes_when_virtually_abelian_etale_fundamental_group}
    Let $f \colon X \to Y$ be a smooth proper morphism between smooth proper varieties, and assume that $\pi_1^{\et}(Y)$ is virtually solvable. Then for any $i \geq 0$, the $F$-isocrystal $R^if_*\cO_{X/K}$ has constant slopes.
\end{thm}
\begin{proof}
    Throughout, we will implicitly use \autoref{Berthelot_conjecture}. Consider the Stein factorization $X \xrightarrow{g} Z \xrightarrow{h} Y$ of $f$. Then $g$ is smooth, $h$ is finite étale and $R^if_*\cO_{X/K} = h_*R^ig_*\cO_{X/K}$. By (the proof of) \cite[Proposition 2.8.(2)]{Tsuzuki_Constancy_of_Newton_polyong_of_F_isocrystals_on_AVs_and_isotriviality_of_families_of_curves}, it is enough to show that the $F$-isocrystal $R^ig_*\cO_{X/K}$ has constant slopes. Given that $\pi_1^{\et}(Z) \inc \pi_1^{\et}(Y)$ has finite index, $\pi_1^{\et}(Z)$ is still virtually solvable, so we may and will assume that $Z = Y$, i.e. that $f_*\cO_X = \cO_Y$. Note that we may verify that the slopes are constant after pulling back by any surjection $Y' \to Y$, so we may assume that $\pi_1^{\et}(Y)$ is in fact solvable. 
    
    Assume first that $k = \overline{\bF}_p$. Throughout this argument, we will implicitly use that the overconvergent $F$-isocrystal $R^if_*\cO_{X/K}$ and the local system $R^if_*\overline{\bQ}_\ell$ admit a model over a finite field (since $f$ does). By \cite[Proposition 6.2.6 and Theorem 3.4.1]{Deligne_Weil_II}, the local system $R^if_*\overline{\bQ}_\ell$ is semisimple, so the connected component $G^0$ of its monodromy group is also semisimple by \cite[Theorem 1.3.8]{Deligne_Weil_II}. However $\pi_1^{\et}(Y)$ is solvable, so $G^0$ must be solvable too. We therefore deduce that $G^0 = 1$, i.e. $R^if_*\overline{\bQ}_\ell$ has finite monodromy. After a finite étale base change of $Y$, we deduce that $R^if_*\overline{\bQ}_\ell$ is constant. Let us now transfer the same statement to the isocrystal $R^if_*\cO_{X/K}$. Note that by \cite[Corollaire 1.3]{Chiarellotto_LeStum_Sur_la_purete_de_la_cohomologie_cristalline} (see also \cite[Theorem 1]{Katz_Messing_Some_consequences_of_the_RH_for_varieties_over_finite_fields} in the projective case), the characteristic polynomials of the Frobenius action at each point (on a model over a finite field) of $R^if_*\overline{\bQ}_\ell$ and $R^if_*\cO_{X/K}$ agree. Since $R^if_*\cO_{X/K}$ is also semisimple by \cite[Theorem 6.6.2]{Kedlaya_Fourier_transforms_and_p_adic_Weil_II} (see also \cite[Corollary 3.5.2]{daddezio_The_monodromy_groups_of_lisse_sheaves_and_overconvergent_F_isocrystals}), we deduce by \cite[Corollary 3.5.5.(1)]{daddezio_The_monodromy_groups_of_lisse_sheaves_and_overconvergent_F_isocrystals} that $R^if_*\cO_{X/K}$ is also constant after this base change. In particular, it has constant slopes.

    Let us now deduce the general case. We may spread out $f$ to obtain a smooth proper morphism $f_T \colon X_T \to Y_T$, where both $X_T$ and $Y_T$ are smooth and proper over a scheme $T$, which is itself connected and smooth over $\overline{\bF}_p$, and such that $f_T \times_T \Spec k = f$. Write $\breve{\bQ}_p \coloneqq \Frac(W(\overline{\bF}_p))$. Let $U \inc Y_T$ be a dense open subset such that the slopes of $R^if_*\cO_{X_T/\breve{\bQ}_p}$ are constant (see e.g. \cite[Theorem 3.12]{Kedlaya_Notes_on_isocrystals}). Up to replacing $T$ by the image of $U$ (which is open by flatness), we may assume that $U$ surjects onto $T$. Now, let $t \in T(\overline{\bF}_p)$. Since there exists a surjection $\pi^{\et}_1(Y) \surj \pi_1^{\et}(Y_t)$ by \stacksproj{0C0P} (this is the only moment where properness of $Y$ is used, and there is most likely a way around this hypothesis), we obtain that $\pi_1^{\et}(Y_t)$ is also solvable. We then see by the previous case that $R^if_*\cO_{X_T/\breve{\bQ}_p}$ also has constant slopes along $Y_t$ for all $t \in T(\overline{\bF}_p)$, so it has constant slopes on the whole $Y_T$. In particular, the same property holds for $R^if_*\cO_{X/K}$.
\end{proof}

\subsection{Convergent isocrystals on non-positive varieties}

Throughout, we fix a smooth projective variety $X$ over $k$ such that $\mu_{\max}(\Omega_X^1) \leq 0$. Recall that a vector bundle $\cV$ on $X$ is said to be \emph{numerically flat} if both $\cV$ and $\cV^{\vee}$ are nef. As will be implicitly used in the following lemma, the assumption that $\mu_{\max}(\Omega^1_X) \leq 0$ ensures that any $\mu$-semistable vector bundle is automatically strongly $\mu$-semistable (see \cite[Proposition 4.2]{Esnault_Shiho_Convergent_isocrystals_on_simply_connected_varieties}).

\begin{lemma}\label{lem:nice_lattice_and_numerically_flat}
	Let $\mathcal{E}$ be a convergent isocrystal on $X$. Then there exists a locally free lattice $E$ of $\cE$ whose restriction $E_X$ to the Zariski site of $X$ is a numerically flat vector bundle.
\end{lemma}
\begin{proof}
	By the proof of \cite[Theorem 4.3]{Esnault_Shiho_Convergent_isocrystals_on_simply_connected_varieties}, there exists a locally free lattice $E$ such that $E_X$ admits a filtration whose graded pieces are strongly $\mu$-semistable and with vanishing Chern classes (this last part follows from \cite[Proposition 3.1]{Esnault_Shiho_Convergent_isocrystals_on_simply_connected_varieties}). In particular, all these vector bundles are numerically flat by \cite[Proposition 5.1]{Langer_On_the_S_fundamental_group_scheme}, so $E_X$ is numerically flat too.
\end{proof}

Recall the definition of the $S$-universal cover $\widetilde X^S \rightarrow X$ (see below \cite[Definition 6.1]{Langer_On_the_S_fundamental_group_scheme}). Its main purposes for us is that it naturally trivializes numerically flat vector bundles as follows: if we fix $x \in X(k)$, then for any numerically flat bundle $N$ on $X$, we have a natural isomorphism
\[ f^*N \cong \mathcal{O}_Z\otimes_k (N \otimes k(x)). \]  
We will use this to trivialize $E_X$, and then passing further to the perfection of $\ttilde{X}^S$ will allow us to trivialize the whole crystal $E$. This will essentially conclude the proof of \autoref{main_thm_isocrystals} in our case.

We will need the following general properties of (perfections of) $S$-universal covers:

\begin{lemma}\label{lem: H^0 and H^1 of universal cover}
    Let $Y$ denote the perfection of the $S$-universal cover $\widetilde X^S$ of $X$. Then $H^0(Y,\mathcal{O}_Y)=k$, and $H^1(Y,\mathcal{O}_Y)=0$ (the same properties also hold for $\ttilde{X}^S$).
\end{lemma}
\begin{proof}
	Write $Z\coloneqq \widetilde X^S$, and let $g\colon Z\rightarrow X$ be the
	natural map. We first show the statements for $Z$. 
	By \cite[Proposition 2.4]{Zhang_A_Criterion_for_associated_bundles_and_the_weak_Beauville_Bogomolov_decomposition}, we have
	\[
		H^0(Z,\mathcal{O}_Z)=k. 
	\]
	Let us now show that $H^1(Z, \cO_Z) = 0$. Fix $x \in X(k)$, and set $G \coloneqq \pi_1^S(X, x)$. The regular representation $k[G]$ is a filtered union of
	finite-dimensional subrepresentations of $G$, so by Tannakian duality and the construction of $Z$ (see e.g. \cite[Section 2.1]{Zhang_A_Criterion_for_associated_bundles_and_the_weak_Beauville_Bogomolov_decomposition}), we have
	\[
		g_*\mathcal{O}_Z=\varinjlim_\lambda N_\lambda,
	\]
	where each $N_\lambda$ is a numerically flat bundle on $X$. Note that the colimit above only concerns some numerically flat bundles (namely those whose associated $G$-representation lives in $k[G]$), not all of them. 
    
    Since $g$ is affine and cohomology on $X$ commutes with
	filtered colimits, we have
	\[
		H^1(Z,\mathcal{O}_Z)
		=H^1(X,g_*\mathcal{O}_Z)
		=\varinjlim_\lambda H^1(X,N_\lambda).
	\]
	Let $\xi\in H^1(Z,\mathcal{O}_Z)$, choose
	$\xi_\lambda\in H^1(X,N_\lambda)$ mapping to $\xi$, and
	represent it by an extension
    \begin{equation}
		0\longrightarrow N_\lambda
		\longrightarrow N'_\lambda
		\longrightarrow\mathcal{O}_X
		\longrightarrow0.
	\end{equation}
    The map sending $\xi_\lambda$ to $\xi$ can be identified as the composition
	\[
		H^1(X,N_\lambda)
		\xrightarrow{g^*}H^1(Z,f^*N_\lambda)
		\longrightarrow H^1(Z,\mathcal{O}_Z),
	\]
	where the map $g^*N_{\lambda} \rightarrow \mathcal{O}_Z$ is the adjoint of $N\rightarrow g_*\mathcal{O}_Z$. In order to show that $\xi = g^*\xi_{\lambda} = 0$, it is therefore enough to show that the sequence  
    \begin{equation}\label{equation_ex_seq_univ_cover}
		0\longrightarrow g^*(N_\lambda)
		\longrightarrow g^*(N'_\lambda)
		\longrightarrow g^*(\mathcal{O}_X)
		\longrightarrow0.
	\end{equation} splits. Since numerically flat bundles are closed under extensions,
	$N'_\lambda$ is also numerically flat. 
	The universal cover trivializes numerically flat bundles functorially as already mentioned, so the exact sequence \autoref{equation_ex_seq_univ_cover} is given by tensoring the exact sequence of $k(x)$-vector spaces \[ 0 \to N_{\lambda} \otimes k(x) \to N'_{\lambda} \otimes k(x) \to \cO_X \otimes k(x) \to 0 \] by $\cO_Z$. In particular, it splits, so we have proven that $H^1(Z, \cO_Z) = 0$.
    
    Now since $Y=Z_{\perf}=\varprojlim(\cdots \xrightarrow{F} Z \xrightarrow{F} Z)$ is affine over $Z$, we have
	\[
		H^i(Y,\mathcal{O}_Y) = H^i(Z,\varinjlim_{e} F^e_*\mathcal{O}_Z),
	\]
	for any $i \geq 0$. Since $Z$ is qcqs (the map $Z \to X$ is affine by construction, and $X$ is qcqs), we can apply \stacksproj{01Z0} to obtain
    \begin{align*}
		H^0(Z,\varinjlim_{e} F^e_*\mathcal{O}_Z) &= \varinjlim_{e}H^0(Z,F^e_*\mathcal{O}_Z)=k, \\
		H^1(Z,\varinjlim_{e} F^e_*\mathcal{O}_Z) &= \varinjlim_{e}H^1(Z,F^e_*\mathcal{O}_Z)=0. \qedhere
	\end{align*}
\end{proof}

We will also need the following general result about perfect schemes:

\begin{lemma}\label{result about perfect schemes}
    Let $Y$ be a perfect $k$-scheme such that $H^0(Y, \cO_Y) = k$ and $H^1(Y, \cO_Y) = 0$. Then $H^0_{\crys}(Y, \cO_{Y/W}) = W(k)$ and $H^1_{\crys}(Y, \cO_{Y/W}) = 0$. Furthermore, if $E \in \Crys(Y/W)$ is a locally free crystal such that $E_Y \cong \cO_Y^{\oplus r}$ for some $r \geq 0$. Then $E \cong \cO_{Y/W}^{\oplus r}$. 
\end{lemma}
\begin{proof}
    Let us first show that $\RGamma_{\crys}(Y, \cO_{Y/W}) = \RGamma(Y, W\cO_Y)$ (only using that $Y$ is perfect). Since $Y$ is perfect, we know by \cite[Remark F.6]{bhattAbsolutePrismaticCohomology2022} that for all $n \geq 1$, the PD thickening $(Y \inj W_nY, (p))$ (with the usual PD-structure $\gamma_n(p) = p^n/n!)$ is a terminal object of the site $(Y/W_n)_{\crys}$. It follows formally that the natural map $\RGamma_{\crys}(Y, \cO_{Y/W_n}) \to \RGamma(Y, W_n\cO_Y)$ is an isomorphism. Taking (derived) inverse limits gives the sought comparison of cohomologies.

    The usual exact sequences relating $W_n\cO_X$, $W_{n-1}\cO_X$ and $\cO_X$ show by induction that for all $n \geq 1$, we have $H^1(Y, W_n\cO_Y) = 0$. Given that the inverse system $\{H^0(Y, W_n\cO_Y)\}_{n \geq 1}$ satisfies the Mittag--Leffler condition (all maps are surjective), we deduce that \[ H^1_{\crys}(Y, \cO_{Y/W}) \cong H^1(Y, W\cO_Y) = \lim H^1(Y, W_n\cO_Y) = 0. \] We also have that $H^0(Y, W\cO_Y) = W(H^0(Y, \cO_Y)) = W(k)$ by definition and assumption. 
    
    Now, let $E$ be a locally free crystal such that there exists an isomorphism $\phi \colon E_Y \to \cO_Y^{\oplus r}$ for some $r \geq 0$. We will construct isomorphisms $\phi_n \colon E_{W_nY} \to (W_n\cO_Y)^{\oplus r}$ by induction such that for all $n \geq 2$, we have $\phi_n|_{W_{n-1}Y} = \phi_{n-1}$.

    For $n = 1$, set $\phi_1 \coloneqq \phi$. Assume now that $n \geq 2$. Note that since $Y$ is perfect, $W_nY$ is a flat deformation of $Y$ modulo $\bZ/p^n\bZ$. In particular, for any vector bundle $\cV$ on $W_nY$, we have an exact sequence 
    \[ \begin{tikzcd}
        0 \arrow[r] & \cV_Y \arrow[r, "p^{n-1}"] & \cV \arrow[r] & \cV_{W_{n-1}Y} \arrow[r] & 0.
    \end{tikzcd} \] Applying this to $\cV = \HHom(E_{W_nY}, (W_n\cO_Y)^{\oplus r})$ gives an exact sequence 
    \[ \begin{tikzcd}[font=\small, column sep = small]
        0 \arrow[r] & {\HHom(E_Y, \cO_Y^{\oplus r})} \arrow[r, "p^{n-1}"] & {\HHom(E_{W_nY}, (W_n\cO_Y)^{\oplus r})} \arrow[r] & {\HHom(E_{W_{n-1}Y}, (W_{n-1}\cO_Y)^{\oplus r})} \arrow[r] & 0.
    \end{tikzcd} \] The obstruction to lifting $\phi_{n-1} \in H^0(Y, \HHom(E_{W_{n-1}Y}, (W_{n-1}\cO_Y)^{\oplus r}))$ therefore lives in the cohomology group $H^1(Y, \HHom(E_Y, \cO_Y^{\oplus r})) = H^1(Y, \cO_Y)^{\oplus r^2}$, which vanishes by hypothesis. Since $\phi_{n-1}$ is an isomorphism, it is immediate to check that also $\phi_n$ is an isomorphism. Thus, the induction step is finished too.

    Given that $(Y \inj W_nY, \gamma)$ is a terminal object of $(Y/W_n)_{\crys}$ for each $n \geq 1$, we automatically obtain compatible isomorphisms between $E$ and $\cO_{Y/W}^{\oplus r}$ on each site $(Y/W_n)_{\crys}$. In other words, $E \cong \cO_{Y/W}^{\oplus r}$. \qedhere

\end{proof}

\begin{thm}\label{thm:isocrystals_on_non_positive_have_constant_slopes}
	Let $\mathcal{E}$ be a convergent isocrystal on $X$, and let $Y$ denote the perfection of the universal $S$-cover, with induced map $f \colon Y \to X$. Then $f^*\cE \cong \cO_{Y/K}^{\oplus r}$, where $r \coloneqq \rank(\cE)$. In particular, any $F$-isocrystal on $X$ has constant slopes.
\end{thm}
\begin{proof}
    We begin with proving the first statement. By \autoref{lem:nice_lattice_and_numerically_flat}, there exists a locally free lattice $E$ of $\cE$ whose value $E_X$ at $X$ is numerically flat. Let $r$ denote the rank of $E_X$, and let $g \colon \ttilde{X}^S \to X$ denote the $S$-universal cover of $X$, so that $g^*(E_X) \cong \cO_{\ttilde{X}^S}^{\oplus r}$. We therefore obtain by \cite[Corollaire IV.1.2.4]{Berthelot_Cohomologie_cristalline_des_schemas_de_caracteristique_p} that $(g^*E)_{\ttilde{X}^S} = g^*(E_X) \cong \cO_{\ttilde{X}^S}^{\oplus r}$. Pulling back further to the perfection $Y$ of $\ttilde{X}^S$ and combining \autoref{lem: H^0 and H^1 of universal cover} and \autoref{result about perfect schemes} shows that $f^*E \cong \cO_{Y/W}^{\oplus r}$. Tensoring by $\bQ$ gives $f^*\cE \cong \cO_{Y/K}^{\oplus r}$.

    Now, assume furthermore that $\cE$ is an $F$-isocrystal, and let us show that the slopes of $\cE$ are constant. Since $f \colon Y \to X$ is surjective, it is enough to show that $f^*\cE$ has constant slopes. Since $f^*\cE \cong \cO_{Y/K}^{\oplus r}$, the Frobenius action on $f^*\cE$ is given by an $(r \times r)$-matrix with entries in $H^0_{\crys}(Y, \cO_{Y/K}) \cong K$. In particular, the entries remain constant when moving along fibers, so $f^*\cE$ has constant slopes.
\end{proof}

\section{Preparations on the Witt cohomology of $K$-trivial varieties}

\begin{notation}\label{notation_connecting_maps}
    Let $X$ be a scheme in positive characteristic, and let $i \geq 0$ and $n \geq 1$. Then the exact sequence

    \[ \begin{tikzcd}
        0 \arrow[rr] &  & F_*W_n\cO_X \arrow[rr, "V"] &  & W_{n + 1}\cO_X \arrow[rr, "R^n"] &  & \cO_X \arrow[rr] &  & 0
    \end{tikzcd} \]
    gives rise to a connecting morphism 

    \[ \begin{tikzcd}
        {H^i(X, \cO_X)} \arrow[rr, "\delta^{i + 1, n}_X"] &  & {F_*H^{i + 1}(X, W_n\cO_X).}
    \end{tikzcd} \]

    More generally, given a morphism $f \colon X \to Y$, we have a corresponding connecting morphism 

    \[ \begin{tikzcd}
        R^if_*\cO_X \arrow[rr, "\delta^{i+1, n}_f"] &  & F_*R^{i + 1}f_*W_n\cO_X.
    \end{tikzcd} \]
\end{notation}

\begin{proposition}\label{Witt_cohomology_of_K_trivial}
    Let $X$ be a proper scheme of finite type over $k$ of dimension $d$, with $H^d(X, \cO_X) = k$. Assume that $H^d(X, W\cO_{X, \bQ}) \neq 0$. Then the following properties hold:
    
    \begin{enumerate}
        \item\label{itm:free_a} the group $H^d(X, W\cO_X)$ is a free $W(k)$-module of finite rank (we let $h$ denote its rank);
        \item\label{itm:free_b} the connecting morphisms $\delta^{d, n}_X$ are zero for all $n \geq 1$;
        \item\label{itm:free_c} for all $e > 0$, the smallest integer $n \geq 1$ such that \[ H^d(X, W_n\cO_X) \to F^e_*H^d(X, W_n\cO_X) \] is non-zero is $eh - e + 1$, where $h$ denotes the rank of $H^d(X, W\cO_X)$.
    \end{enumerate}
\end{proposition}

\begin{proof}
     Throughout this proof, for the sake of readability, we will remove the ``$F_*$-notations'' everywhere (one should keep in mind that $k$ is perfect). Also, given a $W(k)$-module $M$ of finite length, its length is denoted by $l(M)$. 
     
     Let $H \coloneqq H^d(X, W\cO_X)$, let $\Tors(H)$ be the $W(k)$-submodule consisting of elements annihilated by a $p$-power, and $H_{\free} \coloneqq H/\Tors(H)$. By \cite[Proposition 2.3]{Berthelot_Bloch_Esnault_On_Witt_vector_cohomology_for_singular_varieties}, $H$ is $V$-complete and $H_{\free}$ is free of finite rank. Let us argue that $H_{\free}$ is also $V$-complete (this is most likely well-known). Note that $\Tors(H) \cap V^nH = V^n\Tors(H)$ for any $n \geq 1$ since $FV = p$, so the $V$-completion of $\Tors(H)$ embeds in that of $H$, which is $H$ itself. Furthermore, the torsion submodule $\Tors(H)$ is annihilated by $p^e$ for some $e > 0$ by \cite[Théorème II.2.13]{Illusie_Complexe_de_de_Rham_Witt_et_cohomologie_cristalline} (see also \cite[Lemma 3.2.8]{Baudin_Witt_GR_vanishing_and_applications} in this generality), so its $V$-completion is also $p^e$-torsion. This shows that $\Tors(H)$ is $V$-complete, so $H_{\free}$ is also $V$-complete.
     
     Given that $\dim(X) = d$, the exact sequences 
     \[ \begin{tikzcd}
        0 \arrow[rr] &  & W\cO_X \arrow[rr, "V^n"] &  & W\cO_X \arrow[rr] &  & W_n\cO_X \arrow[rr] &  & 0
    \end{tikzcd} \] show that $H^d(X, W_n\cO_X) \cong H/V^nH$. Note that since $l(H^d(X, \cO_X)) = 1$, we obtain by induction and the above that for all $n \geq 1$, $l(H/V^nH) \leq n$ and we have equality if and only if $\delta_X^{d, j} = 0$ for all $j < n$. 
    
    We will prove that \[ l(H/V^nH) = l(H_{\free}/V^nH_{\free}) = n \] for all $n \geq 1$, thereby showing both \autoref{itm:free_a} and \autoref{itm:free_b} (since both $H$ and $H_{\free}$ are $V$-complete, if the surjection $H \to H_{\free}$ is an isomorphism modulo $V^n$ for all $n \geq 1$, then it is an isomorphism). Given that we already have \[ n \geq l(H/V^nH) \geq l(H_{\free}/V^nH_{\free}) \] for all $n \geq 1$, it is enough to show that $l(H_{\free}/V^nH_{\free}) \geq n$ for all $n \geq 1$. By assumption, $H_{\free} \neq 0$ so by $V$-completeness and $V$-torsion-freeness ($p = FV$ and $H_{\free}$ is $p$-torsion-free), we deduce that for all $n \geq 1$, \[ V^nH_{\free}/V^{n + 1}H_{\free} \neq 0 \] for all $n \geq 1$. This shows immediately that $l(H_{\free}/V^nH_{\free}) \geq n$ for all $n \geq 1$, so we are done with the proof of \autoref{itm:free_a} and \autoref{itm:free_b}.

    Finally, \autoref{itm:free_c} follows from the same proof as in \cite[Theorem 7.1]{Quasi_F^e_splittings_and_quasi-F_regularity}, combined with \cite[Lemma 3.3]{Baudin_On_the_global_and_local_geometry_of_K_trivial_qFsplit_varieties} and Serre duality.
\end{proof}

\section{Relative Witt cohomology in families}

In the previous section, we showed in \autoref{Witt_cohomology_of_K_trivial} that given a proper variety $X$ of dimension $d$ such that $H^d(X, \cO_X) = k$ and $H^d(X, W\cO_{X, \bQ}) \neq 0$, the connecting maps $\delta^{d, n}_X$ vanish and we described precisely the Frobenius action on each Witt cohomology group $H^d(X, W_n\cO_X)$. Our objective in this section is to establish similar results in families, which we will use in \autoref{section_main_thm} to deduce isotriviality statements.

Throughout this section, we will need the following:

\begin{lemma}\label{vanishing_of_p_linear_maps}
    Let $Y$ be an integral $k$-scheme of finite type, and let $\phi \colon \cM \to F^e_*\cN$ be an $\cO_Y$-linear homomorphism between coherent sheaves on $Y$, for some $e > 0$. If $\cN$ is torsion-free, then $\phi$ is zero if and only if for all $y \in Y(k)$, the composition \begin{equation}\label{equation_compoisition_p_linear_lemma}
        \cM \xlongrightarrow{\phi} F^e_*\cN \longrightarrow F^e_*(\cN \otimes k(y))
    \end{equation} is zero. 
    
    Furthermore, let $\phi^* \colon F^{e, *}\cM \to \cN$ be the homomorphism corresponding to $\phi$ by adjunction. Then for any $y \in Y(k)$, the map $\phi^* \otimes k(y) \colon F^{e, *}(\cM \otimes k(y)) \to \cN \otimes k(y)$ is zero if and only the composition displayed in \eqref{equation_compoisition_p_linear_lemma} is zero.
\end{lemma}
\begin{proof}
    The first statement is immediate in the affine case, so it follows in general too. To see the second statement, note that the composition in \eqref{equation_compoisition_p_linear_lemma} factors through a map $\phi_y \colon \cM \otimes k(y) \to F^e_*(\cN \otimes k(y))$. So this composition is non-zero if and only if $\phi_y$ is non-zero. By adjunction, this is equivalent to requiring that the adjoint map $\phi_y^* \colon F^{e, *}(\cM \otimes k(y)) \to \cN \otimes k(y)$ is non-zero. It is now straightforward to see that $\phi_y^* = \phi^* \otimes k(y)$, concluding the proof.
\end{proof}

\subsection{Connecting maps on Witt cohomology in families}

Our objective here is to study the behaviour of the connecting maps $\delta^{i, n}$ in families (see \autoref{notation_connecting_maps}).

\begin{lemma}
\label{prop:sheaf_connecting_homomorphisms_zero}
Let $f \colon X \to Y$ be a proper morphism between $k$-schemes of finite type, with $Y$ integral. Fix integers $i \geq 0$ and $n \geq 1$. Then the following statements are equivalent:

\begin{enumerate}
    \item\label{itm:relative_connecting_map_vanishes} the maps $\delta^{i, j}_f$ vanish generically for all $1 \leq j \leq n$; 
    \item\label{itm:special_connecting_maps_vanish} we have $\delta^{i, j}_{X_y} = 0$ for all $1 \leq j \leq n$ and $y \in Y(k)$ general.
\end{enumerate}
In particular, if in addition $R^if_*\cO_X$ is torsion-free, then these conditions imply that $\delta^{i, j}_f = 0$ for all $1 \leq j \leq n$.

\end{lemma}

\begin{proof}
We will prove the equivalence by induction on $n \geq 1$. Assume that we already settled the case $n = 1$, and let us prove the result for $n \geq 2$. Up to replacing $Y$ by a non-empty open subset $U \inc Y$, we may assume that $\delta^{i, j}_f = 0$ and that $\delta^{i, j}_{X_y} = 0$ for all $1 \leq j \leq n - 1$ and $y \in Y(k)$.

Consider the following commutative diagram, where both the rows and the columns form exact sequences
\begin{equation}
\label{eq:sheaf_connecting_homomorphisms_zero:W_i}
\begin{tikzcd}
    0 \arrow[r] & F^n_*\cO_X \arrow[d, equal] \arrow[r] & F_*W_n\cO_X \arrow[r] \arrow[d, hook] & F_*W_{n - 1}\cO_X \arrow[r] \arrow[d, hook] & 0 
    \\
    0 \arrow[r] & F^n_*\cO_X \arrow[r] & W_{n + 1}\cO_X \arrow[r] \arrow[d, two heads] & W_n\cO_X \arrow[r] \arrow[d, two heads]     & 0 
    \\ & & \cO_X \arrow[r, equal] & \cO_X &  
\end{tikzcd}
\end{equation}
Applying higher direct images yields the compatibility between $\delta^{i, n}_f$ and $\delta^{i, n -1}_f$ displayed in the right triangle of the following commutative diagram: 
\begin{equation*}
\begin{tikzcd}
 &    R^{i-1} f_*\cO_X  \arrow[d,"\delta^{i, n}_f"] \arrow[dr,"\delta^{i, n - 1}_f=0"] & \\
 F^n_* R^i f_* \cO_X \arrow[r] & F_* R^i f_* W_n\cO_X \arrow[r] & F_* R^i f_* W_{n-1} \cO_X. \\
\end{tikzcd}
\end{equation*} 
Note that since $\delta^{i, j}_f = 0$ for $1 \leq j \leq n - 1$, each map below \[ F^n_*R^if_*\cO_X \to F^{n - 1}R^if_*W_2\cO_X \to \dots \to F_*R^if_*W_n\cO_X \] is injective, so their composition is injective too. In particular, we obtain a factorization

\begin{equation*}
\begin{tikzcd}
 &    R^{i-1} f_*\cO_X \arrow[dl, "\zeta^n_f"'] \arrow[d,"\delta^{i, n}_f"] \arrow[dr,"\delta^{i, n - 1}_f=0"] & \\
 F^n_* R^i f_* \cO_X \arrow[r, hook] & F_* R^i f_* W_n\cO_X \arrow[r] & F_* R^i f_* W_{n-1} \cO_X. \\
\end{tikzcd}
\end{equation*}
Fix $y \in Y(k)$. As above, we obtain the following factorization: \[ \begin{tikzcd}
 &    H^{i-1}(X_y, \cO_{X_y}) \arrow[dl, "\zeta^n_{X_y}"'] \arrow[d,"\delta^{i, n}_{X_y}"] \arrow[dr,"\delta^{i, n - 1}_{X_y}=0"] & \\
 F^n_* H^i(X_y, \cO_{X_y}) \arrow[r, hook] & F_* H^i(X_y, W_n\cO_{X_y}) \arrow[r] & F_* H^i(X_y, W_{n-1} \cO_{X_y}). \\
\end{tikzcd} \]
By construction, we have the following commutative diagram:

\begin{equation}\label{diagram_connecting_maps}
\begin{tikzcd}
 & & F^n_* R^i f_* \cO_X \arrow[dr, rightsquigarrow, line width=1pt] \arrow[dd, hook]
\\
%
%
& & & F^n_*H^i (X_y,\cO_{X_y}) \arrow[dd, hook] 
\\
%
%
R^{i - 1} f_* \cO_X \arrow[rr, "\delta^{i, n}_f"'] \arrow[dd,equal] \arrow[dr, rightsquigarrow, line width=1pt] \arrow[uurr, rightsquigarrow, line width=1pt, "\zeta^n_f"] & & 
F_* R^i f_* W_n \cO_X \arrow[dd] \arrow[dr]
\\
%
%
& H^{i-1} (X_y,  \cO_{X_y})  & & 
F_*H^i (X_y,W_n\cO_{X_y} ) \arrow[dd]
\\
%
%
R^{i - 1} f_* \cO_X \arrow[rr] \arrow[dr] & & 
F_* R^i f_* W_{n-1} \cO_X \arrow[dr]
\\
%
%
& H^{i-1} (X_y,  \cO_{X_y}) \arrow[rr] & & F_* H^i(X_y,   W_{n-1} \cO_{X_y}),
\arrow[from=4-2, to=6-2, equal, crossing over]
\arrow[from=4-2, to=4-4,  crossing over, "\delta^{i, n}_{X_y}"' {xshift=2em}]
\arrow[
  from=4-2,
  to=2-4,
  rightsquigarrow,
  "\zeta^n_{X_y}" {pos=-0.17, yshift=.8em},
  line width=1pt,
  crossing over,
  to path={
    (\tikztostart) [blank=soft]
    .. controls +(6,0.3) and +(-2,-1) .. ++(8,1.5)
    .. controls +(1,1) and +(-0.5,-1) .. (\tikztotarget)
    \tikztonodes
  }
]
\end{tikzcd}
\end{equation}
where the square made from the curly arrows also commutes, since both top vertical maps are injective. From this, we immediately obtain that if $\zeta^n_f = 0$ (i.e. if $\delta^{i, n}_f = 0)$ and $R^{i-1}f_*\cO_X \to H^{i-1}(X_y, \cO_{X_y})$ is surjective, then $\zeta^n_{X_y} = 0$ (i.e. $\delta^{i, n}_{X_y} = 0$). We therefore conclude the proof of this direction by cohomology and base change (\cite[Theorem III.12.11]{Hartshorne_Algebraic_Geometry}).

The other direction is similar: if $\zeta^n_{X_y} = 0$ (i.e. if $\delta^{i, n}_{X_y} = 0$), and $R^if_*\cO_X \otimes k(y) \to H^i(X_y, \cO_{X_y})$ is an isomorphism, then the composition \[ R^{i-1}f_*\cO_X \to F^n_*R^if_*\cO_X \to F^n_*(R^if_*\cO_X \otimes k(y)) \] is zero. This implication then follows from the first statement of \autoref{vanishing_of_p_linear_maps}, combined with cohomology and base change.

Hence, we have proven the equivalence for $n \geq 2$ assuming the case $n = 1$. In fact, when $n = 1$, we can run the very same argument, arguing directly on $\delta^{i, 1}_f$ and $\delta^{i, 1}_{X_y}$ instead of defining the auxiliary $\zeta$-maps.
\end{proof}

\subsection{Frobenius action on Witt cohomology in families}

The following result, and especially the properties of the map $\phi \colon R^if_*\cO_X \to F^h_*R^if_*\cO_X$ we define will be one of the keys of the proof of \autoref{main_thm}. We invite the reader to compare the hypotheses below with the conclusions of \autoref{Witt_cohomology_of_K_trivial}.

\begin{lemma}\label{Witt_Frobenius_map_in_families}
    Let $f \colon X \to Y$ be a proper morphism between $k$-schemes of finite type, with $Y$ integral. Fix integers $i \geq 0$ and $h \geq 1$. Assume that $R^if_*\cO_X$ and $R^{i + 1}f_*\cO_X$ are torsion-free, and that for all $y \in Y(k)$, the following properties hold:
    \begin{enumerate}
        \item the natural map $R^if_*\cO_X \otimes k(y) \to H^i(X_y, \cO_{X_y})$ is an isomorphism;
        \item $\delta^{i, n}_{X_y} = 0$ and $\delta^{i+1, n}_{X_y} = 0$ for all $1 \leq n \leq h - 1$;
        \item\label{itm:Frobenius_Witt} for all $j < h$, the Frobenius map $H^i(X_y, W_j\cO_{X_y}) \to F_*H^i(X_y, W_j\cO_{X_y})$ is zero, and it is non-zero for $j = h$.
    \end{enumerate}
    Then the Frobenius maps $R^if_*W_j\cO_X \to F_*R^if_*W_j\cO_X$ are zero for all $j < h$, while $R^if_*W_h\cO_X \to F_*R^if_*W_h\cO_X$ is non-zero. \\
    
    Furthermore, it induces a homomorphism $\phi \colon R^if_*\cO_X \to F^h_*R^if_*\cO_X$, whose adjoint $\phi^* \colon F^{h, *}R^if_*\cO_X \to R^if_*\cO_X$ is non-zero when tensored by $k(y)$, for all $y \in Y(k)$.
\end{lemma}
\begin{proof}
    By \autoref{prop:sheaf_connecting_homomorphisms_zero}, we have that $\delta^{i, n}_f = 0$ and $\delta^{i+1, n}_f = 0$ for all $1 \leq n \leq h - 1$. 
    
    We will prove the vanishing (resp. non-vanishing) statements about the Frobenius $R^if_*W_n\cO_X \to F_*R^if_*W_n\cO_X$ by induction on $1 \leq n \leq h$. Note that the induction hypothesis for $n=h$ and for $n<h$ are the same. Hence, we can treat the two cases in one induction, we just have to be careful to arrive at two different conclusions during the induction step, depending whether $n<h$ or $n=h$. 

    In the case $n = 1$, we have the following commutative diagram
    \begin{equation*}
        \begin{tikzcd}
        R^i f_* \cO_X  \arrow[r] \arrow[d] & F_* R^i f_* \cO_X \arrow[d] \\
        H^i(X_y, \cO_{X_y}) \arrow[r] & H^i(X_y, F_* \cO_{X_y})
        \end{tikzcd}
    \end{equation*}
    Given that $R^if_*\cO_X \otimes k(y) \to H^i(X_y, \cO_{X_y})$ is an isomorphism, the statement follows immediately from \autoref{vanishing_of_p_linear_maps}.

    Assume now that $n \geq 2$ (hence $h \geq 2$ too). By induction, we have a commutative diagram
    \begin{equation*}
    \begin{tikzcd}
    0 \arrow[r] & 
    F_*^{n-1} R^i f_* \cO_X \arrow[r] \arrow[d,"0"] &
    R^i f_* W_n \cO_X \arrow[r] \arrow[d] &
    R^i f_* W_{n-1} \cO_X \arrow[r] \arrow[d,"0"]  &
    0 \\
    %
    %
    0 \arrow[r] & 
    F_*^n R^i f_*  \cO_X \arrow[r] &
    F_* R^i f_*  W_n \cO_X \arrow[r]  &
    F_* R^i f_* W_{n-1} \cO_X \arrow[r]  & 0
\end{tikzcd}
\end{equation*}
By diagram-chasing, we obtain a factorization  \[ 
    \begin{tikzcd}
    0 \arrow[r] & 
    F_*^{n-1} R^i f_* \cO_X \arrow[r] \arrow[d,"0"] &
    R^i f_* W_n \cO_X \arrow[r] \arrow[d] &
    R^i f_* W_{n-1} \cO_X \arrow[r] \arrow[d,"0"]  &
    0 \\
    %
    %
    0 \arrow[r] & 
    F_*^n R^i f_*  \cO_X \arrow[r] &
    F_* R^i f_*  W_n \cO_X \arrow[r]  &
    F_* R^i f_* W_{n-1} \cO_X \arrow[r]  & 0
    \arrow[from=1-4, to=2-2,  crossing over,  "\gamma_{n-1}" description, pos=0.3]
\end{tikzcd} \] such that $\gamma_{n - 1}$ is zero if and only if $R^if_*W_n\cO_X \to F_*R^if_*W_n\cO_X$ is zero. Hence, in the case $n<h$, it is enough to show that $\gamma_{n-1}=0$. In the other case, we will work further with $\gamma_{n-1}$ to arrive to the sought $p^h$-linear homomorphism. Now, consider the following diagram 
\begin{equation*}
\begin{tikzcd}[column sep=0pt]
0 \arrow[dd] & & 0 \arrow[dd]  \\
%
%
& 0 & & 0  \\ 
%
%
F_*^{n-1} R^i f_* \cO_X \arrow[rr,equal] \arrow[dd] \arrow[rd] & & 
F_*^{n-1} R^i f_* \cO_X \arrow[dd] \arrow[rd]
\\
%
%
& F_*^{n} R^i f_* \cO_X  & & 
F_*^{n} R^i f_* \cO_X 
\\
%
%
F_* R^i f_* W_{n-1} \cO_X \arrow[rr,hookrightarrow] \arrow[dd] \arrow[dd] \arrow[rd] & & 
 R^i f_* W_n \cO_X \arrow[dd] \arrow[dd] 
\\
%
%
& F_*^2 R^i f_* W_{n-1} \cO_X  & & 
F_* R^i f_*W_n \cO_X 
\\
%
%
F_* R^i f_* W_{n-2} \cO_X \arrow[rr,hookrightarrow] \arrow[dd] \arrow[dd] \arrow[rd] & & 
 R^i f_* W_{n-1} \cO_X \arrow[dd] \arrow[dd] \arrow[rd] \arrow[rr, two heads] 
 \arrow[ruuu, rightsquigarrow, line width=1pt, pos=0.2, "\gamma_{n-1}", swap] & & 
R^i f_* \cO_X \arrow[luuu, rightsquigarrow, line width=1pt, pos=0.2, "\phi_n", swap]
\\
%
%
& F_*^2 R^i f_* W_{n-2} \cO_X \arrow[dd]  & & 
F_* R^i f_*W_{n-1} \cO_X \arrow[dd]
\\
%
%
0 & & 0 
\\
%
%
& 0 & & 0 
\\
%
%
\arrow[from=2-2, to=4-2,crossing over]
\arrow[from=2-4, to=4-4,crossing over]
\arrow[from=4-2, to=4-4,crossing over,equal]
\arrow[from=4-2, to=6-2,crossing over]
\arrow[from=4-4, to=6-4,crossing over]
\arrow[from=6-2, to=6-4,crossing over,hookrightarrow]
\arrow[from=6-2, to=8-2,crossing over]
\arrow[from=6-4, to=8-4,crossing over]
\arrow[from=8-2, to=8-4,crossing over,hookrightarrow]
\arrow[from=7-1, to=4-2, rightsquigarrow, line width=1pt, crossing over, pos=0.2, "F_*(\gamma_{n-2})=0", swap]
\arrow[from=5-3, to=6-4,crossing over]
\end{tikzcd}
\end{equation*}
By induction, we know that $\gamma_{n-2} = 0$, so we again obtain a factorization $\phi_n\colon R^i f_* \cO_X \to F^n_* R^i f_*\cO_X$ as displayed above. Now, we can create the version of the above diagrams using $X_y$ and $H^i(X_y, \_)$ instead of $X$ and $R^i f_*$, thereby obtaining a variant $\widetilde{\phi}_{n,y} \colon H^i(X_y, \cO_{X_y}) \to F^n_*H^i(X_y, \cO_{X_y})$ of $\phi_n$ on $H^d(X_y, \cO_{X_y})$. Additionally, diagrams with $X$ and $R^if_*$ and  with $X_y$ and $H^i(X_y, \_)$ map to each other, so arguing as in the case of the diagram \eqref{diagram_connecting_maps}, we have a commutative diagram
\begin{equation*}
\begin{tikzcd}
R^i f_* \cO_X \arrow[r,"\phi_n"] \arrow[d] &
F_*^n R^i f_* \cO_X \arrow[d] 
\\
%
%
H^i(X_y,  \cO_{X_y}) \arrow[r,"\widetilde{\phi}_{n,y}"] & 
F_*^n H^i(X_y,\cO_{X_y})
\end{tikzcd}
\end{equation*}
Note that it follows from the assumptions on $X_y$ that $\ttilde{\phi}_{n, y}$ is zero for $n < h$, and non-zero if $n = h$. Given that $R^if_*\cO_X \otimes k(y) \to H^i(X_y, \cO_{X_y})$ is an isomorphism, we deduce the result from \autoref{vanishing_of_p_linear_maps}.
\end{proof}

\section{Isotriviality results on families of $K$-trivial varieties}\label{section_main_thm}

Our objective here is to prove \autoref{main_thm}. We invite the reader to look at \autoref{notation_crystals} for the crystalline notations that we will use. We start with the following result:

\begin{proposition}\label{main_technical_result}
   Let $f \colon X \to Y$ be a smooth proper morphism of relative dimension $d$ between smooth varieties over $k$. Assume that the following properties hold:
   \begin{enumerate}
       \item for all $y \in Y(k)$, $H^d(X_y, \cO_{X_y}) = k$;
       \item there exists $y \in Y(k)$ such that $H^d(X_y, W\cO_{X_y, \bQ}) \neq 0$;
       \item the $F$-isocrystal $R^df_*\cO_{X/K}$ has constant slopes.
   \end{enumerate}
   Then $R^df_*\cO_X$ is a $(p^h - 1)$-torsion line bundle for some $h > 0$. In particular, there exists a finite étale cover $Y' \to Y$ such that if we set $f' \colon X' \coloneqq X \times_Y Y' \to Y'$, then $f'_*\omega_{X'/Y'} \cong \cO_{Y'}$.
\end{proposition}
\begin{proof}
    For now, let $y \in Y(k)$. By \cite[Corollaire II.3.5]{Illusie_Complexe_de_de_Rham_Witt_et_cohomologie_cristalline}, $H^d(X_y, W\cO_{X_y, \bQ})$ is the maximal sub-$F$-isocrystal of $H^d_{\crys}(X_y/K)$ whose slopes are $< 1$. Recall from \autoref{Berthelot_conjecture} that $R^df_*\cO_{X/K}$ is an $F$-isocrystal on $Y$, whose fiber at $y \in Y$ is precisely $H^d_{\crys}(X_y/K)$. Since the slopes of $R^df_*\cO_{X/K}$ are constant by assumption, we obtain by the above that for all $y, y' \in Y(k)$, we have \[ \dim_K(H^d(X_y, W\cO_{X_y, \bQ})) = \dim_K(H^d(X_{y'}, W\cO_{X_{y'}, \bQ})). \] 
    Hence, given that there exists $y' \in Y(k)$ such that $H^d(X_{y'}, W\cO_{X_{y'}, \bQ}) \neq 0$ (let $h$ denote its dimension), we deduce that $\dim_K(H^d(X_y, W\cO_{X_y, \bQ})) = h$ for all $y \in Y(k)$.

    Let us now verify the hypotheses of \autoref{Witt_Frobenius_map_in_families}. We have that $R^{d + 1}f_*\cO_X = 0$ and that $\delta^{d + 1, n}_{X_y} = 0$ for all $n \geq 1$ for dimensional reasons. It also holds by cohomology and base change (\cite[Theorem III.12.11]{Hartshorne_Algebraic_Geometry}) that $R^df_*\cO_X$ is a line bundle such that $R^df_*\cO_X \otimes k(y) \to H^d(X_y, \cO_{X_y})$ is an isomorphism for all $y \in Y$. Finally, we know that $\delta^{d, n}_{X_y} = 0$ and that \autoref{itm:Frobenius_Witt} from \autoref{Witt_Frobenius_map_in_families} holds from the previous paragraph and \autoref{Witt_cohomology_of_K_trivial}. 

    We therefore obtain that there is a morphism $F^{h, *}R^df_*\cO_X \to R^df_*\cO_X$ whose fiber at each $y \in Y(k)$ is non-zero. Since $R^df_*\cO_X$ is a line bundle, this shows that $F^{h, *}R^df_*\cO_X \cong R^df_*\cO_X$, so $R^df_*\cO_X$ is $(p^h -1)$-torsion. In particular, there exists a finite $\bZ/(p^h - 1)\bZ$-étale cover $Y' \to Y$ trivializing this line bundle. Setting $f' \colon X' \coloneqq X \times_{Y} Y' \to X'$, we deduce by flat base change that $R^df_*\cO_{X'} = \cO_{Y'}$. By duality, this implies that $f'_*\omega_{X'/Y'} \cong \cO_{Y'}$.
\end{proof}

In the special case of families of $K$-trivial varieties, we deduce our main theorem:

\begin{thm}[{\autoref{main_thm}}]\label{thm_isotriviality}
    Let $f \colon X \to Y$ be a smooth projective morphism of relative dimension $d$ between smooth projective varieties, such that all fibers have trivial canonical bundle. Assume that there exists $y \in Y(k)$ such that $X_y$ satisfies $H^d(X_y, W\cO_{X_y, \bQ}) \neq 0$, and that $Y$ satisfies either of the following conditions:
    \begin{enumerate}
        \item\label{pi_1_finite} $\pi_1^{\et}(Y)$ is virtually solvable; 
        \item\label{max_slope} $Y$ is birational to a smooth projective variety $Y'$ such that $\mu_{\max}(\Omega^1_{Y'}) \leq 0$.
    \end{enumerate}
    Then there exists a finite morphism $T \to Y$ and an isomorphism $X \times_Y T \cong X_y \times T$ over $T$ (in particular, all closed fibers are isomorphic). Furthermore, we may choose $T \to Y$ as the composition of an étale morphism and a power of the Frobenius. 
\end{thm}
\begin{proof}
    Let $X \xrightarrow{g} Z \xrightarrow{h} Y$ denote the Stein factorization of $f$. Note that $h$ is étale and $g$ is smooth, since $f$ is smooth. In particular, $Z$ is also smooth. Note also that it is enough to show that the morphism $g \colon X \to Z$ is isotrivial, in the sense of the theorem.
    
    By assumption and \cite[Exercise III.12.4]{Hartshorne_Algebraic_Geometry}, there exists $L \in \Pic(Z)$ such that $\omega_{X/Y} \cong g^*L$. Let us first show that $L$ is trivialized by a finite étale cover of $Z$.

    Thanks to \autoref{main_technical_result}, it is enough to show that the $F$-isocrystal $R^dg_*\cO_{X/K}$ has constant slopes. Since $R^df_*\cO_{X/K} = h_*R^dg_*\cO_{X/K}$, we are in fact reduced to showing that the $F$-isocrystal $R^df_*\cO_{X/K}$ has constant slopes (see the proof of \cite[Proposition 2.8.(2)]{Tsuzuki_Constancy_of_Newton_polyong_of_F_isocrystals_on_AVs_and_isotriviality_of_families_of_curves}).

    In the case where $\pi_1^{\et}(Y)$ is virtually solvable, the result follows from \autoref{constant_slopes_when_virtually_abelian_etale_fundamental_group}. In the case where $Y$ is birational to a smooth projective variety $Y'$ such that $\mu_{\max}(\Omega^1_{Y'}) \leq 0$, then we know by \autoref{thm:isocrystals_on_non_positive_have_constant_slopes} that any $F$-isocrystal on $Y'$ has constant slopes. We then obtain that the same property holds on $Y$ by \cite[Proposition 2.8.(1)]{Tsuzuki_Constancy_of_Newton_polyong_of_F_isocrystals_on_AVs_and_isotriviality_of_families_of_curves}.

    We may now base change to the finite étale cover trivializing $L$, and hence assume that $\omega_{X/Z} \cong \cO_X$. Pick $y \in Y(k)$. Since $-K_{X/Z}$ is in particular nef, we know by \cite[Theorem 1.6]{Zhang_A_Criterion_for_associated_bundles_and_the_weak_Beauville_Bogomolov_decomposition} (see also the earlier articles \cite{Ejiri_Splitting_of_algebraic_fiber_spaces_with_nef_relative_anti_canonical, Patakfalvi_Zdanowicz_Beauville_Bogomolov_in_pos_char}) that after fixing $z \in Z(k)$, there exists a faithfully flat surjective morphism $\ttilde{Z}^S \to Z$ from a scheme $\ttilde{Z}^S$, and an isomorphism $X \times_Z \ttilde{Z}^S \cong X_z \times_k \ttilde{Z}^S$ over $\ttilde{Z}^S$. Furthermore, it follows from the argument of \emph{loc. cit.} that there exists a $g$-ample line bundle $A$ such that the above isomorphism sends $A \times_Z \ttilde{Z}^S$ to $A_z \times_k \ttilde{Z}^S$ (up to isomorphism).
    
    The caveat is $\ttilde{Z}^S$ may be a huge scheme (for us, it is the $S$-universal cover of $Z$). The rest of this proof will therefore be devoted to showing that there exists another scheme $T$ with a morphism $T \to Z$ that is the composition of an étale map and some power of the Frobenius, such that the family $X \to Z$ is trivialized after base change to $T$. We will follow the ideas of \cite{Patakfalvi_Zdanowicz_Beauville_Bogomolov_in_pos_char}. To do so, we need to recall the definition of the Isom-scheme. Given $i \in \{1, 2\}$, let $(T_i, L_i)$ be a pair consisting of a flat projective $Z$-scheme $T_i$ and a relatively ample line bundle $L_i$ on $T_i$. We then define the Isom-scheme $\mathrm{Isom}_Z((T_1, L_1), (T_2, L_2))$ via its functor of points as follows: given a $Z$-scheme $W$, we have \[ \Hom_Z(W, \mathrm{Isom}_Z\left((T_1, L_1), (T_2, L_2))\right) \coloneqq \{\alpha \colon T_1 \times_Z W \xrightarrow{\cong_W} T_2 \times_Z W \: | \: \mathrm{pr}_1^*L_1 \cong_{W} \alpha^*\mathrm{pr}_1^*L_2\}, \] where the notation $\cong_W$ for line bundles means that they only differ by the pullback of a line bundle from the base. This functor is representable by a quasi-projective $Z$-scheme, as explained in \cite[Construction 7.5]{Patakfalvi_Zdanowicz_Beauville_Bogomolov_in_pos_char}.
    
    Let us come back to our setup. With the $g$-ample line bundle $A$ and $z \in Z(k)$ we introduced two paragraphs above, consider the Isom-scheme \[ I \coloneqq \mathrm{Isom}_Z\left((X, A), (X_z \times_k Z, A_z \times_k Z)\right).\] Note that $I \times_Z I \cong \mathrm{Isom}_I\left((X \times_Z I, A \times_Z I), (X_z \times_k I, A_z \times_k I))\right)$, and this scheme admits an $I$-point given by the diagonal $I \to I \times_Z I$. Thus, there exists an isomorphism $X \times_Z I \cong X_z \times_k I$ over $I$. In order to conclude the proof, we therefore need to show that the morphism $I \to Z$ is given by the composition of a finite étale map and a finite universal homeomorphism (this latter map would then factor some power of the Frobenius).
    
    Note that the group scheme $G \coloneqq \mathrm{Isom}_k((X_z, A_z), (X_z, A_z))$ acts on $I$. Since the construction of $I$ is stable under base change and $X \to Z$ splits after base changing to the faithfully flat map $\ttilde{Z}^S \to Z$ (together with the compability with respect to $A$), we obtain an isomorphism $I \times_Z \ttilde{Z}^S \cong G \times_k \ttilde{Z}^S$ over $\ttilde{Z}^S$. Hence, the map $I \to Z$ is surjective, flat, and in fact a $G$-torsor in the fpqc topology. 
    
    The important point for us is that the group scheme $G$ is finite, see \cite[Proposition 10.1]{Patakfalvi_Zdanowicz_Beauville_Bogomolov_in_pos_char}. Let $G^0 \inc G$ denote the connected component of the identity. Then $I/G = Z$ by \cite[Proposition 2.6.4]{Brion_Some_structure_theorems_for_algebraic_groups}, and $I/G^0 \to I/G$ is a $G/G^0$-torsor. In particular, $I/G^0 \to I/G = Z$ is a finite étale morphism, while $I \to I/G^0$ is a finite universal homeomorphism.
\end{proof}

Note that our theorem only considers projective families, and projectivity of the family is strongly used at the end of the proof. Nonetheless, it is sometimes meaningful to consider proper families: for example, moduli of quasi-polarized K3 surfaces contain a lot of compact subspaces (see the references in \autoref{rem:real_hyperbolic}). Motivated by understanding these moduli too, we prove the following slight extension of our result:

\begin{thm}\label{proper_version}
    Assume that $p > 5$, and let $f \colon X \to Y$ be a smooth proper morphism of relative dimension $2$ between smooth proper varieties, such that all fibers have trivial canonical bundle. Assume that there exists $L \in \Pic(X)$  which is fiberwise big and nef, that there exists $y \in Y(k)$ such that $X_y$ satisfies $H^2(X_y, W\cO_{X_y, \bQ}) \neq 0$, and that $Y$ satisfies either of the following conditions:
    \begin{enumerate}
        \item\label{pi_1_finite} $\pi_1^{\et}(Y)$ is virtually solvable; 
        \item\label{max_slope} $Y$ is birational to a smooth projective variety $Y'$ such that $\mu_{\max}(\Omega^1_{Y'}) \leq 0$.
    \end{enumerate}
    Then there exists a finite morphism $T \to Y$ and a birational isomorphism $X \times_Y T \stackrel{\sim}{\dashrightarrow} X_y \times T$ over $T$, inducing fiberwise isomorphisms. Furthermore, we may choose $T \to Y$ as the composition of an étale morphism and a power of the Frobenius.
\end{thm}
\begin{remark}
    If we assume that $L$ is generically ample over $Y$ instead, it follows from the proof that we can remove the assumption that $p > 5$, and replace ``birational'' by ``isomorphism'' above. In fact, we believe that the same conclusions hold, even without the generic ampleness condition on $L$. 
\end{remark}
\begin{proof}
    We can argue precisely as in the proof of \autoref{thm_isotriviality} to show that, up to an étale base change of the base, we have $\omega_{X/Y} \cong \cO_X$. Unfortunately, we cannot continue to mimic the proof of \autoref{thm_isotriviality} due to the lack of projectivity of $f$, so let us find a remedy for that.

    Note that a big and nef line bundle $L$ on a smooth projective surface $S$ with $K_S \equiv 0$ over any field $K$ is automatically semiample by the log abundance theorem for surfaces \cite[Theorem 1.2]{Tanaka_Minimal_models_and_abundance_for_positive_characteristic_log_surfaces}. Hence, $L$ is fiberwise semi-ample, so it is in fact relatively semi-ample by \cite[Theorem 1.2]{Witaszek_Relative_semiampleness_in_mixed_characteristic}. Consider the relative canonical model \[ f' \colon X' \coloneqq \Proj_Y \left(\bigoplus_{m \geq 0} f_*(L^{\otimes m}) \right)\to Y, \] which is by construction a \emph{projective} morphism. Our objective is to apply \cite[Theorem 1.6] {Zhang_A_Criterion_for_associated_bundles_and_the_weak_Beauville_Bogomolov_decomposition} with $f'$, so let us verify its hypotheses.
    
    Note that by flatness of $f$ and the fact that $H^i(X_y, L^{\otimes m}) = 0$ for $m \gg 0$ (see e.g. \cite[Proposition 2.1]{Szpiro_Sur_le_theoreme_de_rigidite}), we deduce by cohomology and base change that $R^if_*(L^{\otimes m}) = 0$ for all $i > 0$ and $m \gg 0$. In particular, we obtain by \stacksproj{081B} that the Proj construction commutes with arbitrary base change, from which it is easy to see that $f' \colon X' \to Y$ is flat. Furthermore, it follows also that for all $y \in Y$, the map $X_y \to X'_y$ is the minimal resolution of the normal surface $X'_y$, which has at worst Du Val singularities. Since $p > 5$, its singularities are therefore strongly $F$-regular by \cite[Theorem 1.1]{Hara_Classification_of_two_dimensional_F_regular_and_F_pure_singularities}. Furthermore, since $f'$ is flat with normal Gorenstein fibers and $Y$ is in particular normal Gorenstein, we see $X'$ is also normal and Gorenstein. Finally, letting $\pi \colon X' \to X$ be the induced map, then we have $\omega_X = f^*\omega_Y = \pi^*(f')^*\omega_Y$, so the projection formula gives that $\pi_*\omega_X = (f')^*\omega_Y$. In particular, $\pi_*\omega_X$ is a line bundle, so it must be equal to $\omega_{X'}$. All and all, we have proven that $\omega_{X'/Y} \cong \cO_{X'}$.
    
    Thus, we have verified all the hypotheses of \cite[Theorem 1.6] {Zhang_A_Criterion_for_associated_bundles_and_the_weak_Beauville_Bogomolov_decomposition} for $f'$, so the same argument as in the proof of \autoref{thm_isotriviality} gives that the family $X' \to Y$ can be trivialized after a finite base change, which is the composition of an étale and a power of the Frobenius. After this base change, we may therefore assume that $X' = Y \times X'_y$ for some $y \in Y(k)$. Hence, we obtain a commutative diagram 
    \[ \begin{tikzcd}
        X \arrow[rd] \arrow[rr, "h", dashed] &               & Y \times X_y \arrow[ld] \\
        & Y \times X'_y &   
    \end{tikzcd} \] over $Y$, and by construction $h$ induces a birational map fiberwise, and hence an isomorphism since the fibers are minimal surfaces.
\end{proof}

\section{Certain Witt-supersingular loci are covered by $\bP^1$'s.}
\label{sec:supersingular}

The objective in this section is to show that our main theorem is as sharp as it could be, in the case of K3 surfaces and principally polarized abelian varieties, hence showing the second Addendum from \autoref{main_thm}. 

\subsection{The case of principally polarized abelian varieties}

We will use standard terminology for abelian varieties. Namely, a morphism $\lambda \colon A \to \bighat{A} \coloneqq \Pic^0_{A/k}$ is said to be \emph{symmetric} if $\bighat{\lambda} = \lambda$, under the usual identification between $A$ and its bi-dual. A \emph{polarization} is a symmetric isogeny $\lambda \colon A \to \bighat{A}$, and a \emph{principal polarization} is a polarization that is an isomorphism. We also extend all these definitions in a straightforward way to abelian schemes over any base. 

Given a polarization $\phi \colon B \to A$, we define $\phi^*\lambda$ to be the following isogeny:
\[ \begin{tikzcd}
    B \arrow[r, "\phi"] & A \arrow[r, "\lambda"] & \bighat{A} \arrow[r, "\bighat{\phi}"] & \bighat{B}
\end{tikzcd} \]
(note that it is never a principal polarization, unless $\phi$ is an isomorphism and $\lambda$ is principal). Recall also that the $p$-rank $f(A)$ of $A$ is the unique integer such that $A[p](k)$ has cardinal $p^{f(A)}$. Note that $A$ is Witt-supersingular (i.e. $H^{\dim(A)}(A, W\cO_{A, \bQ}) = 0$) if and only if $f(A) \leq \dim(A) - 2$ by \cite{Yobuko_Quasi_F_split_and_Hodge_Witt}. 

The following result and its proof were suggested by discussions with ChatGPT Astra:

\begin{lemma}\label{technical_chatGPT_lemma}
    Let $(A, \lambda)$ be a principally polarized abelian variety, such that $f(A) \leq \dim(A) - 2$. Then there exists an isogeny $\phi \colon B \to A$ such that $\ker(\phi^*\lambda) \cong \alpha_p \times \alpha_p$ and $\ker(\phi) \cong \alpha_p$. 
\end{lemma}
\begin{proof}
    Let $\bD$ denote the contravariant Dieudonn\'e functor of $p$-divisible groups and finite abelian group schemes. 
	We refer to \cite{Demazure_Lecture_on_p_divisible_groups}	for more details on Dieudonn\'e modules. 
	Let $M\coloneqq \bD(A[p^\infty])$, which is also canonically isomorphic to $H^1_\mathrm{crys}(A/W)$. 
	Then $\bD(A[p])$ can be identified as $M/pM$. 
	The principal polarization on $A$ gives an alternating pairing $\langle -,- \rangle$ on $M$ satisfying
	\[
		\langle F(-),- \rangle= \sigma\langle -,V(-) \rangle,
	\] 
	where $\sigma$ is the Frobenius on $W$. Furthermore, the fact that $\lambda$ is principal implies that the map $M \to M^{\vee}$ sending $v \in M$ to $v^* \coloneqq \langle-, v\rangle \in M^{\vee}$ is an isomorphism. This is the setup for the notations. 
	
    \begin{claim}
        There exists $v \in M$ such that 
    \begin{align*}
		v &\notin pM,\\
		\langle FM+VM, v \rangle &\subset pW,\\
		\langle Fv, v \rangle &\in p^2W. 
	\end{align*} 
    \end{claim}
    \begin{proof}[Proof of the claim]
		Assume first that $a(A) \coloneqq \dim_{k} \Hom(\alpha_p, A[p])\geq 2$, and consider the sub-$W$-module
	\[
		S\coloneqq \{w\in M \ |\ \langle FM+VM, w \rangle \subset pW \}.
	\]
	We can define a map on $S$ as follows. 
	\begin{align*}
		h: S &\rightarrow W,\\
			v &\mapsto \frac{\langle Fv, v \rangle}{p}. 
	\end{align*}
	It is well-defined, since $\langle Fv,v \rangle \in pW$ by construction of $S$. Note that the reduction $\overline{h} \colon S/p \to W/p = k$ of $h$ modulo $p$ is a homogeneous polynomial of degree $p+1$. 
	Now $\dim_k S/pM = a(A)$, as $S/pM$ is exactly the locus in $M/pM$ where $F=V=0$. The non-trivial zeroes of the homogeneous polynomial $\overline{h}$ therefore define a projective variety in $\bP^{a(A) - 1}$, so it must admit a $k$-point $0 \neq u \in S/pM$. Any lift $v \in S$ of $u$ satisfies the conclusion of the claim. 
	
	If $a(A)=1$, then by the classification of finite length Dieudonn\'e modules (see e.g. \cite[Proposition 3.2]{Pries_A_short_guide_to_p_torsion_of_abelian_varieties_in_characteristic_p}), we have
	\[
		(M/pM)_{\mathrm{loc-loc}} \cong \bE/\bE(F^d+ V^d),
	\]
	where $\bE$ is the Dieudonn\'e ring $k\{F,V\}$ over $k$, and $d=\dim(A)-f(A) \geq 2$. 
	We can then identify $1 \in \bE/\bE(F^d+ V^d)$ with some element in $M/pM$, and lift it to $z\in M$. Let us show that $v=F^dz$ satisfies the requirements. 
	The fact that $v \notin pM$ is automatic. 
	For the second and third requirements, we compute:
	\begin{align*}
		\langle FM, F^dz \rangle&= \sigma(p \langle M, F^{d-1}z \rangle) \subset pW;\\
		\langle VM, F^dz \rangle&= \langle VM, -V^dz +y \rangle\\
		&= -\sigma^{-1}(p \langle M, V^{d-1}z \rangle) + \langle VM, y \rangle \subset pW, \text{ where $y\coloneqq (F^d+V^d)z \in pM$};\\
		\langle F^{d+1}z, F^dz \rangle&= \sigma(p \sigma(p \langle F^{d-1}{z}, F^{d-2}z \rangle)) \subset p^2W.
	\end{align*}
	This finishes the proof of the claim. \renewcommand{\qedsymbol}{$\blacksquare$}
    \end{proof}
	
	Consider the surjection
	\[
		\xi\colon M \rightarrow k,\ w \mapsto \langle w, v \rangle \mod p. 
	\]
	Note that $FM+VM$ are sent to zero, by the assumption $\langle FM+VM, v \rangle \subset pW$. 
	Hence endowing a Dieudonn\'e module structure on $k$ via $F=V=0$, the map $\xi$ becomes also a Dieudonn\'e module homomorphism. 
	Moreover, $\xi$ factors through $M \rightarrow M/pM$, identifying $k$ as a quotient of $M/pM$. 
	By the anti-equivalence between finite abelian group schemes and Dieudonn\'e modules of finite length, this gives a length $p$ subgroup scheme $H$ of $A[p]$. 
	Since $F=V=0$ on $H$, we have $H\cong \alpha_p$. 
	Set $B\coloneqq A/H$. 
	We can first identify 
	\[
		N\coloneqq\bD(B[p^\infty])=\ker \xi
	\]
	via the natural projection map $A \rightarrow A/H=B$. 
	Note that $pM \subset N \subset M$, so we have also $M^\vee \subset N^\vee \subset \frac{1}{p}M^\vee$. 
	By taking a symplectic basis of $M$ containing $v$, it is not hard to see that
	\[
		N^\vee = M^\vee + W \cdot \frac{1}{p} v^*.
	\]
	Now, take the induced polarization $(\phi^\vee)^*\lambda^{-1}$ on $B^\vee$, and consider the corresponding maps on Dieudonn\'e modules.
	\[\begin{tikzcd}
		{B^\vee} && {N^\vee} & \\
		{A^\vee} & A & {M^\vee} & M \\
		& B && N
		\arrow["{\phi^\vee}", from=1-1, to=2-1]
		\arrow["\lambda^{-1}", from=2-1, to=2-2]
		\arrow["\phi", from=2-2, to=3-2]
		\arrow[from=2-3, to=1-3]
		\arrow["{w^* \mapsfrom w}"', from=2-4, to=2-3]
		\arrow[from=3-4, to=2-4]
	\end{tikzcd}\]
	Identifying $M$ with $M^\vee$, we see that
	\[
		\bD(\ker (\phi \circ \lambda^{-1} \circ \phi^\vee)) =
		N^\vee / N \cong W/pW \cdot \left(\frac{1}{p} v \right) + W/pW \cdot v',
	\]
	where $v' \in M$ is any element satisfying
    $\langle v',v \rangle=1$. 
	
	\begin{claim}
		There is an isomorphism $\ker (\phi \circ \lambda^{-1} \circ \phi^\vee) \cong \alpha_p\times \alpha_p$.
	\end{claim}
	\begin{proof}[Proof of the claim]
		It suffices to show $F=V=0$ on $N^\vee / N$ by the anti-equivalence and classification of finite abelian group schemes. 
	By assumption on $v$, we have $\langle Fv', v \rangle, \langle Vv', v \rangle \in pW$, hence $Fv',Vv' \in N$. 
	Similarly, we have
	\begin{align*}
		\left\langle F(p^{-1}v), M \right\rangle= -\sigma(p^{-1}\langle VM, v\rangle) \in W;\\
		\left\langle V(p^{-1}v), M \right\rangle= -\sigma^{-1}(p^{-1}\langle FM, v\rangle) \in W,
	\end{align*}
	which implies that $F(p^{-1}v), V(p^{-1}v) \in M$ since the pairing is perfect. Then,
	\begin{align*}
		\left\langle F(p^{-1}v), v \right\rangle= \sigma(p^{-1})\langle Fv,v \rangle= p^{-1} \langle Fv,v \rangle \in pW; \\
		\left\langle V(p^{-1}v), v \right\rangle= \sigma^{-1}(p^{-1})\langle Vv,v \rangle= -p^{-1} \sigma^{-1}(\langle Fv,v \rangle) \in pW. 
	\end{align*}
	This shows that $F(p^{-1}v), V(p^{-1}v) \in N$. \renewcommand{\qedsymbol}{$\blacksquare$}
	\end{proof}
	Thus, the isogeny $\lambda^{-1}\circ \phi^{\vee}\colon B^\vee \rightarrow A$ satisfies the conclusion of the lemma.
\end{proof}

We can now reproduce Moret-Bailly's construction (see \cite{Moret_Bailly_Familles_de_courbes_et_de_varietes_abeliennes_sur_P1_II, Rossler_Schroer_Moret_Bailly_families_and_non_liftable_schemes}) to show the following result:

\begin{theorem}\label{Witt_ss_locus_covered_by_P1_AV}
    Let $(A, \lambda)$ be a principally polarized abelian variety such that $f(A) \leq \dim(A) - 2$. Then there exists a principally polarized abelian scheme $(\cA, \Lambda)$ over $\bP^1$ with the following properties:
    \begin{enumerate}
        \item\label{Witt_ss_locus_covered_by_P1_AV_a} there exists $t_0 \in \bP^1(k)$ such that $(\cA_{t_0}, \Lambda_{t_0}) \cong (A, \lambda)$;
        \item\label{Witt_ss_locus_covered_by_P1_AV_b} any fiber of $\cA \to \bP^1$ is isomorphic to at most finitely many other fibers (even after forgetting polarizations).
    \end{enumerate}
\end{theorem}
\begin{proof}
    Recall that given a morphism $Y \to S$ of schemes, we can construct the relative Frobenius morphism $F_{Y/S} \colon Y \to Y^{(p)}$ over $S$ (see e.g. \stacksproj{0CC9}). If $Y$ happens to be a group scheme over $S$, then $Y \to Y^{(p)}$ happens to be a group scheme, and hence we can make sense of the group scheme $Y[F] \coloneqq \ker(F_{Y/S} \colon Y \to Y^{(p)})$.
    
    Let us move to the construction of the fibration. First, let us construct a group scheme $\cH$ over $\bP^1$, whose fiber over a point $x \in \bP^1(k)$ (i.e. a line $\ell_x$ in $\bA^2$) is precisely $\ell_x[F]$. In fact, this is rather straightforward: Consider $\cO(-1)$ as an $\bA^1$-bundle over $\bP^1$, then its fiber at $x \in \bP^1(k)$ is precisely $\ell_x$. Note that $\cO(-1)$ can be endowed with a relative group scheme structure over $\bP^1$, so we can take $\cH \coloneqq \cO(-1)[F]$, the kernel of the relative Frobenius over $\bP^1$. Note that since we have a natural injection $\cO(-1) \inc \cO \oplus \cO$ (here, $\cO$ means the trivial $\bA^1$-bundle $\bP^1 \times \bA^1)$, taking Frobenius kernels gives an inclusion $\cH \inc (\alpha_p \times \alpha_p)_{\bP^1}$.

    We are now in place to construct $\cA$. Pick $\phi \colon B \to A$ as in \autoref{technical_chatGPT_lemma}, and set $\cB \coloneqq B \times \bP^1$, which we see as a group scheme over $\bP^1$. By construction, $B$ contains the subgroup $\alpha_p \times \alpha_p$ as a subgroup, so we obtain an inclusion of group schemes $\cH \inc (\alpha_p \times \alpha_p)_{\bP^1} \inc \cB$ over $\bP^1$. Set $\cA \coloneqq \cB/\cH$. 
    
    Define the isogeny $\Lambda' \colon \cB \to \bighat{\cB}$ by taking the product of $\phi^*\lambda$ with $\bP^1$, and let us show that $\Lambda'$ descends to a principal polarization $\Lambda$ on $\cA$. To do so, let us use the standard theory of Weil pairings: we have a pairing $e_{\Lambda'} \colon \ker(\Lambda') \times_{\bP^1} \ker(\Lambda') \to \bG_{m, \bP^1}$, and $\Lambda'$ descends to $\cA$ if and only if $\cH \inc \ker(\Lambda')$ and $e_{\Lambda'}|_{\cH \times \cH}$ is trivial (see \cite[Proposition 11.25]{Moonen_van_der_Geer_Abelian_varieties}\footnote{although the statement is only phrased over fields, the same proof works over general base schemes}). The fact that $\cH \inc \ker(\Lambda')$ follows by construction. Seeing that $e_{\Lambda'}$ annihilates $\cH \times \cH$ can be done fiberwise, where we can for example combine \cite[Théorème 2.3.(ii)]{Moret_Bailly_Familles_de_courves_et_de_vars_abeliennes_sur_P1_I} and \cite[Proposition 11.20]{Moonen_van_der_Geer_Abelian_varieties}.

    At this point, we need to show that $(\cA, \Lambda) \to \bP^1$ satisfies properties \autoref{Witt_ss_locus_covered_by_P1_AV_a} and \autoref{Witt_ss_locus_covered_by_P1_AV_b}. We start with \autoref{Witt_ss_locus_covered_by_P1_AV_a}. First, note that for each $t \in \bP^1$, the fiber $(\cA_t , \Lambda_t)$ is principally polarized and is isomorphic to $(B/\cH_t, \Lambda_t)$ (the quotient here commutes with fibers, since $\cB \to \cA$ is an $\cH$-torsor). Since $\ker(\phi) = \alpha_p \hookrightarrow \alpha_p \times \alpha_p=\ker(\phi^*\lambda)$, there exists $t_0 \in \bP^1(k)$ such that $\cH_{t_0} = \ker(\phi)$. So the fiber $\cA_{t_0}$ is isomorphic to $A$ and is endowed with the polarization $\Lambda_{t_0}$. By construction, $\phi^*\Lambda_{t_0} = \phi^*\lambda$, hence $\Lambda_{t_0}= \lambda$ as well. Indeed, we can spell out the equality $\phi^*\Lambda_{t_0} = \phi^*\lambda$, which is just $\phi^\vee\Lambda_{t_0} \phi= \phi^\vee\lambda\phi$. Since $\phi$ is surjective, this implies $(\Lambda_{t_0}-\lambda)(A) \subseteq \ker(\phi^\vee)$, hence $\Lambda_{t_0}-\lambda=0$. 

    We are therefore left to show the non-isotriviality statement \autoref{Witt_ss_locus_covered_by_P1_AV_b}. We will argue as in the proof of \cite[Corollary 3.3]{Rossler_Schroer_Moret_Bailly_families_and_non_liftable_schemes}. Note that essentially by construction, we have that $\Lie_{\cB/\bP^1} \cong \cO^{\oplus g}$ (we set $g \coloneqq \dim(A)$), and that the kernel of $\Lie_{\cB/\bP^1} \to \Lie_{\cA/\bP^1}$ is precisely $\cO(-1)$. Hence, we obtain by \cite[Theorem 1.2]{Rossler_Schroer_Moret_Bailly_families_and_non_liftable_schemes} the exact sequence (analogous to that for relating tangent bundles under foliations \cite[Corollary 3.3]{Ekedahl_Foliations_and_inseparable_morphisms}):
    \[ \begin{tikzcd}
        0 \arrow[r] & \cO(-1) \arrow[r] & \cO^{\oplus g} \arrow[r] & \Lie_{\cA/\bP^1} \arrow[r] & \cO(-p) \arrow[r] & 0.
    \end{tikzcd} \]
    Note that the cokernel of $\cO(-1) \to \cO^{\oplus g}$ must be equal to $\cO^{\oplus g - 2} \oplus \cO(1)$, so we have an exact sequence 
    \[ \begin{tikzcd}
        0 \arrow[r] & \cO^{\oplus g - 2} \oplus \cO(1) \arrow[r] & \Lie_{\cA/\bP^1} \arrow[r] & \cO(-p)  \arrow[r] & 0.
    \end{tikzcd} \] Given that $\Ext^1(\cO(-p), \cO^{\oplus g - 2} \oplus \cO(1)) = H^1(\bP^1, \cO(p)^{\oplus g - 2} \oplus \cO(p + 1)) = 0$, we deduce that $\Lie_{\cA/\bP^1} \cong \cO^{\oplus g - 2} \oplus \cO(1) \oplus \cO(-p)$. We can now argue precisely as in the proof of \cite[Corollary 3.3]{Rossler_Schroer_Moret_Bailly_families_and_non_liftable_schemes} to deduce \autoref{Witt_ss_locus_covered_by_P1_AV_b}.
\end{proof}

\subsection{The case of K3 surfaces}

Recall the following terminology: a K3 surface $S$ is \emph{supersingular} if its Picard rank is $22$ (this is equivalent to the fact that $H^2(S, W\cO_{S, \bQ}) = 0$ by the Tate conjecture for K3 surfaces). Recall also that $p$ denotes the characteristic of the algebraically closed base field $k$ we started with. Most of the argument below was obtained via assistance with the free version of ChatGPT.

\begin{theorem}[{\cite{Bragg_Lieblich_Twistor_spaces_for_supersingular_K3_surfaces}}]\label{families:of_K3s}
    Assume that $p > 2$, and let $S$ be a supersingular K3 surface. Then there exists a smooth projective morphism $f \colon \cX \to \bP^1$ for some smooth projective variety $\cX$ with the following properties:
    
    \begin{enumerate}
        \item there exists $t_0 \in \bP^1(k)$ such that $\cX_{t_0} \cong S$.
        \item all fibers are supersingular K3 surfaces, and a given closed fiber is isomorphic to at most finitely many other ones.  
    \end{enumerate}
\end{theorem}
\begin{remark}
    We do not know whether the statement of \autoref{families:of_K3s} also holds for $p = 2$.
\end{remark}
\begin{proof}
    Throughout, we will use the terminology of \cite{Bragg_Lieblich_Twistor_spaces_for_supersingular_K3_surfaces}. Let $\sigma_0$ denote the Artin invariant of $S$, and assume first that $\sigma_0 \geq 2$. Let $\Lambda$ be the supersingular K3 lattice of $S$ (i.e. $\Lambda = \Pic(S)$), and set $\ttilde{\Lambda} \coloneqq \Lambda \oplus U_2(p)$, as in \cite[Notation 3.5.4]{Bragg_Lieblich_Twistor_spaces_for_supersingular_K3_surfaces} (as in \emph{loc. cit.}, the two canonical isotropic generators of $U_2(p)$ are denoted by $e$ and $f$). Pick a class $\alpha \in H^2_{\mathrm{fppf}}(S, \mu_p)$ whose image in $\mathrm{Br}(S)[p]$ is non-zero, and such that the associated twisted K3 surface $\cS$ (i.e. $B\mu_p$-torsor) over $S$ is transcendental with respect to the marking $\Lambda \to \Pic_S$, thereby giving a $k$-point in the moduli $\mathscr{S}^0_{\Lambda}$ (see the beginning of Section 3.5 from \emph{loc. cit.}). Using that $\sigma_0 \geq 2$ and \cite[Lemma 4.2.14 and Lemma 3.2.4]{Bragg_Lieblich_Twistor_spaces_for_supersingular_K3_surfaces}, we can find an isotropic vector $v$ satisfying the hypotheses of \cite[Theorem 4.2.10]{Bragg_Lieblich_Twistor_spaces_for_supersingular_K3_surfaces}, and hence if $U$ denotes the intersection of the twistor line $f_v \colon \bG_a \inj \overline{M}_{\ttilde{\Lambda}_0}$ associated to $v$ in the period domain with the open $\overline{M}^{\langle e \rangle}_{\ttilde{\Lambda}_0}$ consisting of characteristic subspaces not intersecting $\langle e \rangle$, then the inclusion $U \inj \overline{M}^{\langle e \rangle}_{\ttilde{\Lambda}_0}$ lifts to a morphism $U \to \mathscr{S}^0_{\Lambda}$ whose image contains the twisted K3 surface $\cS$.
    
    Let $S_{\Lambda}$ denote the more classical moduli space of supersingular K3 surfaces marked by $\Lambda$, so that by construction there is a forgetful map $\mathscr{S}^0_{\Lambda} \to S_{\Lambda}$, sending the twisted K3 surface $\cS$ to our original K3 surface $S$. We now have to argue that the composition $U \to \mathscr{S}^0_{\Lambda} \to S_{\Lambda}$ is non-constant. Thanks to the commutative diagram \[  \begin{tikzcd}
        && \mathscr{S}^0_{\Lambda} \arrow[rr] \arrow[d]                             &  & S_{\Lambda} \arrow[d]    \\
        U \arrow[rr, hook] \arrow[rru] && \overline{M}^{\langle e \rangle}_{\ttilde{\Lambda}_0} \arrow[rr] &  & \overline{M}_{\Lambda_0},
    \end{tikzcd} \] constancy of $U \to S_{\Lambda}$ would show that $U$ is included in a fiber of $\overline{M}^{\langle e \rangle}_{\ttilde{\Lambda}_0} \to \overline{M}_{\Lambda_0}$. 
    
    Let us argue that this cannot be the case, so pick $x \in U(k)$ a general point (hence with maximal Artin invariant), corresponding to a characteristic subspace $\ttilde{K} \inc \ttilde{\Lambda}_0 \otimes k$. Set also $W \coloneqq \ttilde{K} \cap F^*\ttilde{K}$. As in the beginning of the proof of Lemma 3.2.9 from \emph{loc. cit.}, the tangent space of $\overline{M}_{\ttilde{\Lambda}_0}$ at $x$ is isomorphic to $\Hom(W, k)$ (up to choosing an isomorphism $F^*\ttilde{K}/W \cong k$), and the inclusion of the tangent space of $U$ in it is given by sending a generator to the linear functional $\xi \mapsto  \xi.v$ (recall that $\dim(U) = 1$). Similarly, the inclusion of the tangent bundle of a fiber of $\overline{M}_{\ttilde{\Lambda}_0}^{\langle e \rangle} \to \overline{M}_{\Lambda_0}$ containing $x$ is given by sending a generator to the linear functional $\xi \mapsto \xi.e$. Thus, in order to show that the induced map $U \to \overline{M}_{\Lambda_0}$ is not constant, it suffices to show that there exists no $c \in k^{\times}$ such that $(-, v) = c(-, e)$. By contradiction, assume that such a $c \in k^{\times}$ exists. As in the proof of Lemma 3.2.9 of \emph{loc. cit.}, let $w$ be a generator of the line $\ell_{\ttilde{K}} = \ttilde{K} \cap \phi(\ttilde{K}) \cap \dots \cap \phi^{\sigma_0}(\ttilde{K})$, so that $\{w, \phi^{-1}(w), \dots, \phi^{-\sigma_0 + 1}(w)\}$ is a basis of $W$, and let $\lambda_v \coloneqq v.\phi^{-\sigma_0 + 1}(w)$ and $\lambda_e \coloneqq e.\phi^{-\sigma_0 + 1}(w)$. Since $v$ and $e$ are non-zero, it follows from \emph{loc. cit.} that $\lambda_v \neq 0$ and $\lambda_e \neq 0$. By assumption, we have that $\lambda_v = c\lambda_e$. However, as explained in \emph{loc. cit.}, we have $\lambda_v^p = v.\phi^{-\sigma_0 + 2}(w)$ and $\lambda_e^p = e.\phi^{-\sigma_0 + 2}(w)$ (recall that $\sigma_0 \geq 2$), so $\lambda_v^p = c\lambda_e^p$. Combining the two equations, we obtain that $c \in \bF_p^{\times}$. Hence, we have that $v$ and $ce$ are two $\bF_p$-vectors of $\ttilde{\Lambda}_0$ whose pairing with $W$ are the same, and hence as claimed in \emph{loc. cit.}, we must have $v = ce$ (briefly, the genericity assumption on $x$ ensures that $\ttilde{K}$ is strictly characteristic, so the lines $\phi^i(\ell_{\ttilde{K}})$ span the whole $\ttilde{\Lambda}_0$). However, recall that $v.e \neq 0$ by assumption, so we reached a contradiction.

    Thus, we have obtained a non-constant morphism $U \to S_{\Lambda}$. Recall that $S_{\Lambda}$ is almost proper, meaning that it satisfies the existence part of the valuative criterion of properness (combine  \cite[Corollary 5.1.8]{Bragg_Lieblich_Twistor_spaces_for_supersingular_K3_surfaces} and the proof of \cite[Proposition 1.16]{Ogus_A_crystalline_Torelli_theorem_for_supersingular_K3_surfaces}). Thus, the morphism $U \to S_{\Lambda}$ can be extended to a morphism $\bP^1 \to S_{\Lambda}$. This gives rise to a proper family $\cY \to \bP^1$ of $\Lambda$-marked supersingular K3 surfaces, with $S$ appearing as one of the fibers (say at $t_0 \in \bP^1(k))$. 
    
    Unfortunately, it is not clear that this family is projective (although our argument below shows that it is locally projective), so let us modify it away from $t_0$. Although it will not show in what will follow, we will perform flops as in \cite[Proposition 2.8]{Ogus_A_crystalline_Torelli_theorem_for_supersingular_K3_surfaces}. Consider the map $\Lambda \to \Pic_{\cY/\bP^1}$ coming from the $\Lambda$-marked structure, and the induced injection $\Lambda \to \Lambda(t_0) = \Pic_S$, where we refer the reader to the paragraph below Proposition 5.11 in \emph{loc. cit.} (or to \cite[Definition 5.3]{Liedtke_Lectures_on_supersingular_K3_surfaces_and_the_crystalline_Torelli_theorem}) for the notation $\Lambda(s)$ for $s \in \bP^1$. Even though this is not strictily necessary for the proof, note that the map $\Lambda \inj \Lambda(t_0) = \Pic_S$ is an isometric embedding between two abstractly isometric lattices, so it is an isomorphism by comparing discriminants. Pick an ample line bundle $L$ on $S$ such that $L \cdot \delta \neq 0$ for all $\delta \in \Lambda^{\vee}$ with $\delta^2 = -2$ (the hyperplanes $\{L\cdot \delta = 0\} \inc (\Pic_S)_{\bR}$ for $\delta \in \Lambda^{\vee}$ with $\delta^2 = -2$ form a locally finite family, so we may find a $\bQ$-line bundle on $S$ avoiding them and then clear denominators). By the previous remark, we obtain that $L \in \Lambda$. For any $s \in \bP^1$, we have inclusions $\Lambda \inc \Lambda(s) \inc \Lambda^{\vee}$ as previously, so the image of $L$ in $\Lambda(s)$ belongs by construction to a unique ample cone $\alpha_s$, and it follows that given a specialization $s \leadsto t$, we have $\alpha_t \inc \alpha_s$. Thus, we obtained by definition a new morphism $\bP^1 \to P_{\Lambda}$ to the period domain with ample cones, and hence by supersingular Torelli (\cite[Corollary 5.1.8]{Bragg_Lieblich_Twistor_spaces_for_supersingular_K3_surfaces}) a new smooth proper $\Lambda$-marked family $\cX \to \bP^1$ of supersingular K3 surfaces. Let us show that this family is projective, and that the two families $\cX$ and $\cY$ are isomorphic in a neighbourhood of $t_0 \in \bP^1(k)$. Let $\cL \in \Pic_{\cY/\bP^1}(\bP^1)$ be the image of $L$ under the marking $\Lambda \to \Pic_{\cY/\bP^1}$. The Leray spectral sequence \[ \begin{tikzcd}
        \Pic(\bP^1) \arrow[rr] &  & \Pic(\cY) \arrow[rr] &  & \Pic_{\cY/\bP^1}(\bP^1) \arrow[rr] &  & {H^2_{\et}(\bP^1, \bG_m)}
    \end{tikzcd} \] as well as the fact that the Brauer group $H^2_{\et}(\bP^1, \bG_m)$ vanishes gives that $\cL$ can be represented by a line bundle (which we will still denote $\cL$), and by construction we have that $\cL|_{\cY_{t_0}} \cong L$. Given that $L$ is ample, we deduce that $\mathcal{\cL}$ is relatively ample in a neighbourhood $V$ of $t_0$. In particular, in this very neighbourhood $V$, the a priori new ample cone $\alpha_s$ we constructed actually agrees with the usual ample cone of $\cY_s$, so the family is unchanged by crystalline Torelli. On the other hand, $\cL$ may not have been relatively ample on the whole $\bP^1$, and the point of the construction $\cX \to \bP^1$ was precisely to remedy this issue: if $\cH$ is the image of $L$ under $\Lambda \to \Pic_{\cX/\bP^1}$, the corresponding line bundle (apply the same Brauer vanishing argument as previously) is by construction ample fiberwise, so we are done.

    Thus, we have constructed a smooth projective family $\cX \to \bP^1$ of $\Lambda$-marked supersingular K3 surfaces, with $\cX_{t_0} \cong S$ and such that the induced map $\bP^1 \to S_{\Lambda}$ is non-constant. We are now left to show the non-isotriviality statement, so assume by contradiction that there exists a closed fiber which is isomorphic to infinitely many other ones. Pick a relatively ample line bundle $\cH$ on $\cX$ as in the previous paragraph, and let $d > 0$ be the fiberwise degree of $\cH$. Note that there are only finitely many isomorphism classes of ample line bundles of degree $d$ on a given K3 surface up to the action of the automorphism group (e.g. by the cone conjecture for K3 surfaces in odd characteristic, see \cite{Lieblich_Maulik_A_note_on_the_cone_conjecture_for_K3_surfaces_in_postitive_characteristic}), so by contradiction there exists $t \in \bP^1(k)$ such that for infinitely many $s \in \bP^1(k)$, there exists an isomorphism $\cX_t \cong \cX_s$ sending $\cH_t$ to $\cH_s$. Pick an uncountable algebraically closed field extension $k' \supseteq k$, and consider the Isom-scheme $I \coloneqq \Isom_{\bP^1_{k'}}((\cX_{k'}, \cH_{k'}), (\cX_t \times \bP^1_{k'}, \cH_t \times \bP^1_{k'}))$, see e.g. the end of the proof of \autoref{thm_isotriviality}.
    
    Since infinitely many fibers are isomorphic to $\cX_t$ together with the polarization, we obtain that the map $I \to \bP^1_{k'}$ is dominant (say its image contains the non-empty open subset $V \inc \bP^1)$. The family $\cX_{k'} \to \bP^1_{k'}$ is by construction trivialized after pulling back to $I$, so all closed fibers on $V$ are isomorphic to one another. On the other hand, the period map $V \to (S_{\Lambda})_{k'}$ is non-constant, so this would mean that the K3 surface $(\cX_t)_{k'}$ admits uncountably many non-isomorphic markings: this is impossible. We are therefore done with the proof, in the case where $\sigma_0 \geq 2$. \\

    Finally, assume that $\sigma_0 = 1$. In this case, it is well-known that $S$ is the Kummer surface associated to $E \times E$, where $E$ is a supersingular elliptic curve. By \autoref{Witt_ss_locus_covered_by_P1_AV}, there exists a projective abelian scheme $\cA \to \bP^1$ such that one of the fibers is $E \times E$, all fibers are supersingular abelian surfaces, and such that a given fiber is isomorphic to at most finitely many other ones. We can now take $\cX$ to be the relative Kummer family over $\bP^1$ as in the beginning of \cite[Section 4]{Schroer_Some_CY_threefolds_with_obstructed_deformations} (recall that $p \neq 2$), and deduce the result by \cite[Theorem 1.2.(iii)]{Li_Zou_A_note_on_Fourier_Mukai_partners_of_abelian_varieties_over_positive_characteristic_fields}.
\end{proof}

\bibliographystyle{amsalpha} 
\bibliography{bibliography}
\end{document}